\documentclass[11pt]{amsart}
\usepackage{amsmath,amsthm,amsfonts,amssymb,amstext,hyperref,enumerate,needspace}
\hypersetup{hidelinks}
\numberwithin{equation}{section}
\allowdisplaybreaks

\newtheorem{theorem}{Theorem}[section]
\newtheorem{proposition}[theorem]{Proposition}
\newtheorem{lemma}[theorem]{Lemma}
\newtheorem{corollary}[theorem]{Corollary}
\theoremstyle{definition}

\newtheorem{remark}[theorem]{Remark}

\newcommand{\abs}[1]{\left\vert #1\right\vert}
\newcommand{\R}{\mathbb{R}}
\newcommand{\Z}{\mathbb{Z}}
\newcommand{\PR}{\mathbb{P}}
\newcommand{\ES}{\mathbb{E}}
\newcommand{\NM}{\mathbb{N}}
\newcommand{\cnctd}{\leftrightarrow}
\newcommand{\Cz}{\mathcal C_0}
\newcommand{\dch}{d_{\mathrm{chem}}}
\newcommand{\dre}{d_{\mathrm{res}}}
\newcommand{\Tlim}{\mathcal T}
\newcommand{\iic}{\nu_{\mathrm{IIC}}}
\newcommand{\wto}{\Rightarrow}
\newcommand{\Cch}{C_{\mathrm{chem}}}
\newcommand{\Cre}{C_{\mathrm{res}}}
\newcommand{\Cvo}{C_{\mathrm{vol}}}

\newcommand{\T}{\Tlim}

\newcommand{\ind}{\mathbf 1}

\newcommand{\weak}{\xrightarrow{\mathrm w}}
\newcommand{\norm}[1]{\lVert #1\rVert}

\title[Random walks on critical percolation clusters]{Scaling limits of random walks\\on critical percolation clusters}

\author[M.~Cabezas]{Manuel Cabezas}
\address{Facultad de Matem\'aticas, Pontificia Universidad Cat\'olica de Chile, Santiago, Chile}
\email{mncabeza@mat.uc.cl}

\author[D.~A.~Croydon]{David A.\ Croydon}
\address{Research Institute for Mathematical Sciences, Kyoto University, Kyoto, Japan.}
\email{croydon@kurims.kyoto-u.ac.jp}

\author[A.~Fribergh]{Alexander Fribergh}
\address{D\'epartement de math\'ematiques et de statistique,\newline Universit\'e de Montr\'eal, Montr\'eal, QC, Canada}
\email{alexander.fribergh@umontreal.ca}

\usepackage{xcolor}
\definecolor{purple}{RGB}{112,48,160}
\newcommand{\W}{\mathbf W}
\newcommand{\Wb}{\overline{\mathbf W}}
\newcommand{\Wm}{\mathbf W_{\max}}
\begin{document}

\begin{abstract}
We prove a scaling limit for discrete-time simple random walk on large critical percolation clusters under two assumptions known to hold in high dimensions. Building on the geometric limit of Blanc-Renaudie and Hutchcroft, we identify the limit as Brownian motion on a Brownian spatial tree. The main input is a bulk pattern theorem identifying the limiting density of bounded local observables. For the continuous-time walk we also obtain convergence of local times, cover times, heat kernels, mixing times and collision local times.
\end{abstract}

\maketitle

\section{Introduction}

Pierre-Gilles de Gennes' article \emph{La percolation: un concept unificateur}~\cite{deGennes} introduced the ``ant in the labyrinth'' as a model of transport through a critical random medium. We prove a scaling limit for the discrete-time simple random walk on a large finite critical percolation cluster under the two-point asymptotic and the two-blob property identified by Blanc-Renaudie and Hutchcroft in~\cite{BRH} as conditions leading to conjectured mean field scaling limits for the cluster itself; these are stated below as \textup{(A)} and \textup{(B)}. The limit is Brownian motion on a Brownian spatial tree~\cite{Aldous,Croydon-spatial}.

This discrete-time percolation limit was a central motivation for the program of Ben Arous, Cabezas and Fribergh. Their general invariance principle~\cite{BCF-general} gives four sufficient conditions controlling tree approximation, spatial geometry, volume and resistance. They proved the corresponding walk limit for the trace of a critical branching random walk~\cite{BCF-simple} and for sufficiently spread-out critical lattice trees~\cite{BCF-lattice}, using the historical-process convergence and skeleton estimates of Cabezas, Fribergh, Holmes and
Perkins~\cite{CFHP-historical,CFHP-skeletons}. Earlier work on random and spatial trees~\cite{Croydon-tree,Croydon-spatial} established the limiting diffusion and its relation to the integrated super-Brownian excursion (ISE), introduced by Aldous~\cite{Aldous-ISE}. In parallel work of Croydon, \cite{Croydon-intro,Croydon-rf}, a general result that reduced the understanding of random walks on critical structures to  Gromov-Hausdorff-Prokhorov convergence of their resistance metrics and invariant measures was developed, and it was conjectured this was an appropriate viewpoint for understanding the case of critical percolation. This has since been confirmed for certain continuous-time random walks on high-dimensional critical percolation clusters (see the comment in \cite{BRH}), and also for a corresponding model in two dimensions. Indeed, in a remarkable development, \DJ{}ankovi\'c, Markering, Miller and Yuan~\cite{DMMY} recently proved convergence to $\mathrm{CLE}_6$ Brownian motion for the random walks on large critical triangular-lattice
site-percolation clusters.

Other recent work has resolved longstanding questions about the geometry of high-dimensional critical percolation. Chatterjee, Chinmay, Hanson and Sosoe (CCHS) developed a robust construction of the incipient infinite cluster (IIC)~\cite{CCHS-IIC}, building on the earlier constructions of Kesten~\cite{Kesten-IIC} in two dimensions and those of Hara--Slade~\cite{HS-IIC} and van der Hofstad--J\'arai~\cite{HJ-IIC} in high dimensions. They also identified the limiting law of chemical, pivotal and resistance distances between two distant connected vertices~\cite{CCHS-chem}, and proved the $k$-point asymptotics conjectured by Aizenman and Newman~\cite{AN} for points at comparable separations~\cite{CCHSkpt}, more than forty years after the conjecture was formulated. The comparability restriction is removed in \cite[Thms.~1.4, 1.12]{BRH}. Earlier lace-expansion results of Hara and Slade~\cite{HS-I,HS-II} had established scaling limits for the Fourier transforms of two- and three-point functions in a formulation involving the cluster volume. A central advance in CCHS's approach is that, beyond two-point estimates used as inputs, their arguments do not rely on the lace expansion.

The full geometric scaling limit is established in~\cite{BRH}: the cluster converges to a measured spatial Brownian tree, simultaneously for chemical, pivotal and resistance distances. This gives a full picture about both the spatial structure and the intrinsic geometry of high-dimensional critical clusters. Related work of Cabezas, Croydon, Fribergh and Kawamoto~\cite{CCFK} gives Euclidean range convergence and sharp one-arm asymptotics. As noted above and observed in \cite[Rem.~1.10]{BRH}, the resistance limit and the resistance-form invariance principle~\cite{Croydon-rf} imply a continuous-time random-walk limit, where the walk has rate one along each open bond. The latter process is the so-called variable speed random walk, since the walk moves more quickly away from vertices of higher degree.

The additional issue for discrete time is the clock. This is better approximated by the constant speed random walk, which is the continuous time random walk with holding times of mean one. The invariant measure of this process (and the discrete-time random walk) is the degree measure $\mu_{\deg}=\sum_{x\in\Cz}\deg(x)\delta_x$, where $\deg(x)$ is the number of open bonds incident to $x$. In applying the invariance principle of \cite{Croydon-rf} to deduce a scaling limit for the constant speed random walk, one is led to study the scaling limit of the degree measure. We prove that its rescaled limit is $\Wb=\ES_{\iic}\deg(0)$, where the expectation is that under the IIC measure (see \eqref{iicmeas} below), times the limit of counting measure, which slows the limiting diffusion by $\Wb$. A law of large numbers for the holding times then yields the discrete-time limit.

The measure identification is a consequence of our bulk pattern theorem, an ergodic-type law of large numbers for bounded local observables, with the IIC mean as limiting density. Whereas the metric comparison in~\cite{BRH} uses averaging along connecting paths, the bulk theorem averages over the whole cluster. Applied to the degree, it identifies the speed measure needed for the discrete-time limit.

The interpretation of the IIC as the local law around a typical vertex of a large critical cluster goes back to Aizenman~\cite[\S5]{Aizenman-ISC}. J\'arai~\cite[Thms.~1, 3]{Jarai-pattern} proved in two dimensions that the configuration seen from a uniformly sampled vertex of the union of spanning clusters, or of the $k$th largest cluster in a box for fixed $k$, converges locally to the IIC. These are statements about the sampled vertex after averaging over percolation. In the high-dimensional setting, our bulk theorem gives a law of large numbers in probability for weighted occupation measures, jointly with the limiting environment, and identifies these measures with respect to the resistance metric, as is needed for the walk limits.

For the continuous-time walk we further obtain convergence of local times, cover and cover-and-return times, heat kernels, mixing times and collision local times. These trajectory and process results complement the subdiffusivity results of Kesten~\cite{Kesten-ant}, the high-dimensional IIC spectral-dimension result of Kozma and Nachmias~\cite{KN} confirming the Alexander--Orbach prediction~\cite{AO}, and the resistance and volume methods of~\cite{BJKS,KumagaiMisumi,HHH} (with~\cite{BJKS} giving properties of the random walks on oriented percolation clusters).

\subsection{Setting and hypotheses}

We work with critical Bernoulli bond percolation on the range-$L$ lattice of \cite{BRH}, in dimension $d>6$: its bond set is $E_L=\{\{x,y\}:x,y\in\Z^d,\ 0<\|x-y\|_1\le L\}$, with $L\ge1$ fixed. Let $(\Omega,\mathcal F,\PR)$ be the probability space carrying the percolation configuration. The case $L=1$ is nearest-neighbor percolation. Each bond is open independently with probability $p_c$; we write $\PR=\PR_{p_c}$ for this law and $\omega$ for the configuration. We write $|x|$ for Euclidean norm. For a cylinder event $F$, which depends on finitely many bonds, write $F_x$ for its translate by $x$. Write $\Cz$ for the cluster of the origin, $\tau(x):=\PR(0\cnctd x)$ for the two-point function, $\dch,\dre$ for the chemical and effective-resistance distances of $\Cz$ {(defined in Section~\ref{sec:imports}, with the resistance formula in Section~\ref{ssec:resforms})}, $\mu$ for its counting measure, $\iota:\Cz\hookrightarrow\R^d$ for the inclusion, and $H:=\max_{x\in\Cz}\dch(0,x)$ for its {intrinsic height, that is, its chemical radius from the root.}  Throughout the paper we assume the following two hypotheses, as in~\cite[\S1.3]{BRH}:
\begin{itemize}
\item[\textup{(A)}] \emph{Two-point asymptotics}: $\tau(x)=A_\tau\abs x^{2-d}(1+o(1))$ as $\abs x\to\infty$, for some $A_\tau\in(0,\infty)$.
\item[\textup{(B)}] {\emph{Two-blob property} \cite[\S1.3, display (B)]{BRH}}: there is a probability measure $\iic$ on bond configurations such that, for all cylinder events $F^1,F^2$,
\[\hspace{30pt}\PR\left(\{x\cnctd y\}\cap F^1_x\cap F^2_y\right)=\left(\iic(F^1)\,\iic(F^2)+o(1)\right)\,\PR(x\cnctd y)\]
as $\abs{x-y}\to\infty$, where $\iic$ is the IIC measure defined below. In particular, conditionally on a long connection, the neighborhoods of the two endpoints decouple, each resembling the IIC.
\end{itemize}

The measure $\iic$ in \textup{(B)} is the \emph{incipient infinite cluster (IIC) measure}, obtained by conditioning the origin to be
connected to a distant vertex~\cite{HS-IIC}, \cite[Thm.~1.1 and Cor.~4.2]{HJ-IIC}: for every cylinder event $F$,
\begin{equation}\label{iicmeas}
 \iic(F)=\lim_{\substack{x\in\Z^d\\|x|\to\infty}}
              \PR(F\mid0\cnctd x).
\end{equation}
We write $\ES_{\iic}$ for expectation with respect to this measure. These hypotheses allow us to apply the geometric scaling limit of \cite{BRH}, recalled in Theorem~\ref{thm:BRH}.

The two-point asymptotic in \textup{(A)} was proved by Hara~\cite{Hara} for nearest-neighbor percolation in sufficiently high dimension and by Hara, van der Hofstad and Slade~\cite{HHS} for sufficiently spread-out percolation in $d>6$. Both hypotheses hold in sufficiently high dimension, including the nearest-neighbor model, and for sufficiently spread-out range-$L$ percolation in each $d>6$; see \cite[\S1.3 and Thm.~1.11]{BRH}. \footnote{It is suggested in~\cite[Rem.~1.3]{BRH} that the methods of Chatterjee, Chinmay, Hanson and Sosoe~\cite{CCHS-IIC} should yield \textup{(A)}$\Rightarrow$\textup{(B)} for $d>6$; we assume both hypotheses throughout.}

\subsection{Normalization and conditioning}\label{ssec:normalization}

Let $\NM$ be the canonical excursion measure of super-Brownian motion started at the origin, with spatial generator and branching mechanism
\[ \frac1{2d}\Delta,\qquad \psi(u)=\frac12u^2,\]
respectively. This is the normalization of~\cite[\S1.2]{BRH}. We realize it on rooted measured spatial trees {$(\Tlim,d_\Tlim,\mu_\Tlim,\Phi,o)$; here, $(\Tlim,d_\Tlim,\mu_\Tlim,o)$ is the measured rooted real tree naturally associated with an excursion sampled according to the Itô excursion measure (see \cite{LeGall-rrt} for background), and, conditionally on this measured tree, $\Phi$ is a continuous centered Gaussian field with $\Phi(o)=0$ and covariance}
\[ \operatorname{Cov}(\Phi(u),\Phi(v))
 =\frac1d\,d_\Tlim(o,u\wedge v)\,I_d,\]
where $u\wedge v$ is the last common point of the geodesic arcs $[o,u]$ and $[o,v]$; here $[a,b]$ denotes the unique geodesic arc joining $a$ and $b$ in $\Tlim$. For $0<\NM(A)<\infty$, $\NM[\cdot\mid A]$ denotes normalized restriction to $A$. {The positive constants $\Cch,\Cre,\Cvo$ are those of \cite[Thm.~1.6]{BRH}.} Let $X$ be the resistance-form diffusion on {$(\Tlim,d_\Tlim,\mu_\Tlim)$, started at $o$ (the resistance-form construction is recalled in Section~\ref{ssec:resforms}).} Note that our normalization gives this diffusion would have generator $d^2/dx^2$ on an interval equipped with length measure; it runs at twice the speed of the convention with generator $\tfrac12d^2/dx^2$.

We write $\Rightarrow$ for convergence in distribution and $\xrightarrow{\PR}$ for convergence in probability (under the stated conditioning when applicable). All limits below are taken as $r\to\infty$, unless stated otherwise. Set
\[ v_r=\Cvo r^4,\qquad a_r=\Cre r^2v_r=\Cre\Cvo r^6.\]
(These will represent volume and time scaling factors.) We first work under volume conditionings, based on the events
\[ V_\lambda=\{|\Cz|\ge\lambda v_r\},\qquad  W_\delta=\{v_r\le|\Cz|\le(1+\delta)v_r\},\qquad \lambda,\delta>0,\]
whose limiting laws condition respectively on $\mu_\Tlim(\Tlim)\ge\lambda$ and $\mu_\Tlim(\Tlim)\in[1,1+\delta]$. The chemical-height conditionings and its limiting counterpart are based on events
\[ H_s=\{H>s\Cch r^2\},\qquad  \NM(\cdot\mid\mathrm{rad}(\Tlim,o)>s),\qquad s>0, \]
where $\mathrm{rad}(\Tlim,o)=\sup_{\xi\in\Tlim}d_\Tlim(o,\xi)$. The extension of all the main conclusions to $H_s$ is given separately
in Remark~\ref{rem:heightextension}, after their volume-conditioned proofs. Unless a conditional-law assertion is made, walk convergence is under the annealed law: sample the cluster under the stated conditioning, then the walk given the cluster. The limiting law samples the measured spatial tree and then its diffusion in the same way.

\subsection{Results}

Our principal result is the discrete-time invariance principle, Theorem~\ref{thm:discrete}; its additional measure input is the bulk pattern theorem, Theorem~\ref{thm:pattern}. The continuous-time results follow from the geometric convergence in~\cite{BRH} and
the resistance-form invariance principle~\cite{Croydon-rf}, independently of the bulk pattern theorem.

Write
\[  \mathbf K_r=\left(\Cz,\frac{\dre}{\Cre r^2},\frac\mu{v_r},\frac\iota r,0\right),  \qquad \mathbf K=(\Tlim,d_\Tlim,\mu_\Tlim,\Phi,o).\]
The spatial environment $\mathbf K_r$ consists of the cluster, its rescaled resistance metric and counting measure, its spatial map, and
its root; $\mathbf K$ is the corresponding limiting measured spatial tree. We equip this environment coordinate with the rooted Gromov--\allowbreak Hausdorff--\allowbreak Prokhorov topology with a spatial function (rGHPf), defined in Section~\ref{sec:imports};  Euclidean path space carries the Skorokhod $J_1$ topology. Both spatial walk limits below are joint with this spatially embedded environment.

\begin{theorem}[Discrete time]\label{thm:discrete}
Assume $d>6$, \textup{(A)} and \textup{(B)}. Fix $\lambda>0$. Under $\PR(\cdot\mid V_\lambda)$,
let $(S_k)_{k\ge0}$ be (discrete-time) simple random walk on $\Cz$ started at $0$. Set
\[ \Wb=\ES_{\iic}\deg(0)\in(0,\infty),\qquad  \theta=\frac{\Cvo^{1/2}}{\Cre\Wb}.\]
With $\mathbf K$ distributed according to $\NM(\cdot\mid\mu_\Tlim(\Tlim)\ge\lambda)$, it holds that, with respect to the relevant annealed measures,
\[ \left(\mathbf K_r,\left(r^{-1}S_{\lfloor t v_r^{3/2}\rfloor}\right)_{t\ge0}\right) \ \wto\ \left(\mathbf K,\left(\Phi(X_{\theta t})\right)_{t\ge0}\right).\]
\end{theorem}

The following continuous-time limit also follows from the geometric convergence in~\cite{BRH} and the resistance-form invariance principle~\cite{Croydon-rf}, as observed in \cite[Rem.~1.10]{BRH}. Its metric-space formulation is given in Section~\ref{sec:ctwalk}.

\begin{theorem}[Variable speed random walk, spatial form]\label{thm:space}
In the setting of Theorem~\ref{thm:discrete}, let $X^r$ be the continuous-time walk on $\Cz$, started at $0$, that crosses each open
bond at rate one. Under the annealed law,
\[ \left(\mathbf K_r,(r^{-1}X^r_{a_rt})_{t\ge0}\right) \ \wto\ \left(\mathbf K,(\Phi(X_t))_{t\ge0}\right).\]
\end{theorem}

\renewcommand{\W}{\mathbf W}
\renewcommand{\Wb}{\overline{\mathbf W}}
\renewcommand{\Wm}{\mathbf W_{\max}}

We now state the bulk pattern theorem, which identifies both the spatial distribution of local weights and the intrinsic measure needed for Theorem~\ref{thm:discrete}. (This is the key to suitably adapting Theorem \ref{thm:space} to the discrete-time random walk.) Let $\W:\Z^d\times\Omega\to\R$ be measurable, with $\W(x,\cdot)$ depending on finitely many bond states for each $x$, and $0\le\W\le\Wm$ for a deterministic constant $\Wm<\infty$. For $x\in\Z^d$, let $\theta_x\omega$ be the configuration viewed from $x$: the state of $\{u,v\}$ in $\theta_x\omega$ is the state of  $\{x+u,x+v\}$ in $\omega$. We further assume \emph{translation covariance}, $\W(x,\omega)=\W(0,\theta_x\omega)$: the same local rule is applied at every vertex. We call such a map a \emph{bounded nonnegative local functional}, and abbreviate $\W(x,\omega)$ to $\W(x)$. The vertex degree function $\W(x)=\deg(x)$ is an example, and we will also later consider $\W(x)=\deg(x)^2$ when studying collisions. (The sum of squared degree measures is sometimes called the first Zagreb index, and is one of the oldest topological indices in chemical graph theory, see \cite{GRTW}.) With $\Wb:=\ES_{\iic}[\W(0)]$, we define spatial occupation measures $\nu_r$ and $\nu^{\W}_r$ by setting
\begin{equation}\label{eq:spatialmeasures}
 \nu_r:=\frac1{v_r}\sum_{x\in\Cz}\delta_{x/r},
 \qquad
 \nu_r^{\W}:=\frac1{v_r}\sum_{x\in\Cz}\W(x)\delta_{x/r}.
\end{equation}

\begin{theorem}[Bulk pattern theorem]\label{thm:pattern}
Assume $d>6$, \textup{(A)} and \textup{(B)}. Let $\W$ be a bounded nonnegative local functional, and put $\mu_{\W}:=\sum_{x\in\Cz}\W(x)\delta_x$. Under any of the conditionings $V_\lambda$ or $W_\delta$, with the corresponding limiting law from
Section~\ref{ssec:normalization}, the following hold.
\begin{enumerate}[(i)]
\item \emph{Spatial form.} Jointly with the environment,
\[ \left(\mathbf K_r,\nu_r^{\W}\right)
 \ \wto\ (\mathbf K,\Wb\nu) \]
in rGHPf and the weak topology on finite measures on $\R^d$. Here $\nu(B):=\mu_\Tlim(\Phi^{-1}(B))$ for Borel $B\subseteq\R^d$ is the  occupation measure of the conditioned super-Brownian excursion. Under $W_\delta$, this weighted spatial measure converges, as $r\to\infty$ followed by $\delta\downarrow0$, to $\Wb$ times the ISE, with the normalization of Section~\ref{ssec:normalization}.
\item \emph{Resistance-metric form.} Suppose $\Wb>0$. Let
$d_{P,r}^{\mathrm{res}}$ be the Prokhorov distance between finite
measures on $(\Cz,\dre/(\Cre r^2))$. Then
\[ d_{P,r}^{\mathrm{res}}\left(\frac{\mu_{\W}}{\Wb v_r},\frac\mu{v_r}\right) \longrightarrow0
 \qquad\text{in probability}.\]
\end{enumerate}
\end{theorem}

Part (ii), applied to the vertex degree function, gives the degree-measure convergence used in the discrete-time walk limit. The theorem is proved in Section~\ref{sec:pattern}.

\begin{remark}[Counting local patterns]
Let $F$ specify the states of finitely many bonds around the origin, and let $N_F:=\sum_{x\in\Cz}\mathbf1_{F_x}$ count its
occurrences rooted at cluster vertices. Applying
Theorem~\ref{thm:pattern}(i) with $\W(x)=\mathbf1_{F_x}$ and taking
ratios of total masses gives, under either volume conditioning,
\[ \frac{N_F}{|\Cz|}\longrightarrow\iic(F) \qquad\text{in probability}.\]
\end{remark}

\begin{corollary}[Volume conditioning and the ISE]\label{cor:ise}
{Theorems~\ref{thm:discrete} and~\ref{thm:space} also hold under $W_\delta$} with limiting environment law $\NM(\cdot\mid\mu_\Tlim(\Tlim)\in[1,1+\delta])$. In the iterated limit $r\to\infty$ followed by $\delta\downarrow0$, the environments and walks converge to those on the unit-mass Brownian tree with its Brownian spatial embedding; the mass measure, transported to $\R^d$ by the spatial embedding, is the ISE, in the normalization of Section~\ref{ssec:normalization}.
\end{corollary}

The proof of this corollary, including the mass-scaling argument, is given at the end of Section~\ref{sec:ctwalk}.

We complete the introduction by discussing the applications of our results to other random walk-related quantities.  Concerning local times, Croydon, Hambly and Kumagai~\cite{CHK-time} proved joint convergence of processes and local times in the resistance form setting (as introduced by Kigami, see \cite{Kigami} for background) under uniform two-sided volume bounds with a common doubling gauge function. This was then extended in \cite{Noda,NodaDT} to allow more general spaces to be considered; we will apply Noda's criteria to deduce local time convergence in our setting (the required entropy bound follows from the quantitative lower-mass estimate in~\cite[Eq.~(6.3)]{BRH}). We also apply the cover-time results of~\cite{ACMM}, the heat-kernel and mixing-time methods of~\cite{CH-llt,CHK12}, and Noda's study of collision measures \cite{Noda-collisions}.

For the walk $X^r$ of Theorem~\ref{thm:space}, define its rescaled local times and transition densities by
\[ L_t^r(x)=\frac1{\Cre r^2}\int_0^{a_rt}\mathbf1_{\{X_s^r=x\}}\,ds, \qquad
 p_t^r(x,y)=v_r\mathbf P_x^\omega(X_{a_rt}^r=y),\]
where $\mathbf P_x^\omega$ is the walk law on the given cluster, started at $x$. Write $L$ and $p$ for the local times and transition
densities of $X$ relative to $\mu_\Tlim$; in particular, the local times are characterized as follows,
\[ \int_\Tlim f(\xi)L_t(\xi)\,\mu_\Tlim(d\xi) =\int_0^t f(X_s)\,ds.\]
For a process $Z$ on a state space $F$, its cover and cover-and-return
times are
\[ \tau_{\mathrm{cov}}(Z)=\inf\{t:\{Z_s:0\le s\le t\}=F\},\]
\[ \tau_{\mathrm{cov}}^+(Z)=\inf\{t\ge\tau_{\mathrm{cov}}(Z):Z_t=Z_0\},\]
respectively. If $k_t^Z$ is its transition density relative to its invariant
probability measure $\pi_Z$, set
\[ t_{\mathrm{mix}}^q(Z;\varepsilon)
 =\inf\left\{t>0:\sup_{x\in F}
       \|k_t^Z(x,\cdot)-1\|_{L^q(\pi_Z)}\le\varepsilon\right\}\]
to be its $L^q$-mixing time.

\begin{theorem}[Local times, cover times, heat kernels, mixing times, collision local times]\label{thm:fine-intro}
In the setting of Theorem~\ref{thm:space}, under either $V_\lambda$ or $W_\delta$ with its corresponding limiting law, the following statements hold.
\begin{enumerate}[(i)]
\item Jointly with the measured resistance spaces,
\[ \big((X^r_{a_rt})_{t\ge0},L^r\big) \ \wto\ \big((X_t)_{t\ge0},L\big),\]
in the intrinsic path and local-time sense of Theorem~\ref{thm:fine}.
\item The cover and cover-and-return times satisfy
\[ \frac{\tau_{\mathrm{cov}}(X^r)}{a_r}       \wto\tau_{\mathrm{cov}}(X), \qquad \frac{\tau_{\mathrm{cov}}^+(X^r)}{a_r}       \wto\tau_{\mathrm{cov}}^+(X).\]
\item For every $q\in[1,\infty]$ and $\varepsilon\in(0,1)$,
\[ \frac{t_{\mathrm{mix}}^q(X^r;\varepsilon)}{a_r}       \wto t_{\mathrm{mix}}^q(X;\varepsilon).\]
\item On the convergent representation with correspondences $\mathcal R_r$ of Corollary~\ref{cor:llt}, for every $0<t_0<t_1<\infty$,
\[ \sup_{t\in[t_0,t_1]} \sup_{(x,\xi),(y,\zeta)\in\mathcal R_r}       |p_t^r(x,y)-p_t(\xi,\zeta)|\longrightarrow0
 \quad\text{almost surely}.\]
\item Conditional on the cluster, let $X^{r,1}$ and $X^{r,2}$ be independent copies of $X^r$. Moreover, conditional on the limiting measured tree, let $X^1,X^2$ be independent copies of $X$, started at $o$, and write $C$ for their collision local time associated with $\mu_\Tlim$ in the sense of \cite[Def.~7.3]{Noda-collisions}: it is the positive continuous additive functional of $(X^1,X^2)$ whose Revuz measure is the pushforward of $\mu_\Tlim$ by $u\mapsto(u,u)$. In particular, $C$ increases only at times when $X^1_t=X^2_t$. It then holds that
\[\left(\frac1{\Cre r^2}
       \int_0^{a_rt}
       \mathbf1_{\{X^{r,1}_s=X^{r,2}_s\}}\,ds\right)_{t\ge0}
 \ \wto\
 \left(C_t\right)_{t\ge0}.\]
\end{enumerate}
\end{theorem}

The convergence topologies and proofs are given in Section~\ref{sec:fine}.

\begin{remark}[Discrete-time versions]\label{rem:discrete-fine}
Parts (i) and (ii) of Theorem~\ref{thm:fine-intro} also hold for the discrete-time walk $S$, with clock $\Wb a_r$. For local times,
the normalization is
\[ L_t^{\mathrm{disc},r}(x)
 =\frac1{\Cre r^2\deg(x)}
       \int_0^{\Wb a_rt}\mathbf1_{\{S_{\lfloor u\rfloor}=x\}}\,du;\]
the joint convergence is Corollary~\ref{rem:disclt}. For cover times,
\[ \frac{\tau_{\mathrm{cov}}(S)}{\Wb a_r}
       \wto\tau_{\mathrm{cov}}(X),
 \qquad
 \frac{\tau_{\mathrm{cov}}^+(S)}{\Wb a_r}
       \wto\tau_{\mathrm{cov}}^+(X).\]
These follow from the same cover-time criteria applied to the constant-speed walk with degree speed measure, followed by the holding-time law of large numbers; see the argument after Corollary~\ref{rem:disclt}. As presented in Section \ref{ssec:collisions} below, part (v) also holds for the constant-speed random walk, and can easily be adapted to the discrete-time statement (with suitably modified constants).

Parts (iii) and (iv) do not hold unchanged for the unsmoothed discrete-time walk: nearest-neighbour clusters are bipartite, so the walk has period two. Discrete-time formulations use the degree-based stationary measure
\[ \pi_r^{\mathrm{disc}}(x) =\frac{\deg(x)}{\sum_{y\in\Cz}\deg(y)} \]
and must account for this periodicity, for example by averaging the transition kernels at times $n$ and $n+1$, as in~\cite{CHK12,CH-llt}.
\end{remark}

\subsection{Proof outline}

Section~\ref{sec:imports} records the geometric convergence from~\cite{BRH}; Subsection~\ref{sec:transfer} explains how to transfer results under conditioning on $V_\lambda$ to conditioning on $W_\delta$. The proof of the pattern theorem in Section~\ref{sec:pattern} has two steps.
\begin{enumerate}[(i)]
\item We sum squared centered local weights over all clusters meeting a fixed Euclidean box. The two-blob hypothesis \textup{(B)} gives decorrelation for distant pairs: expanding the squares introduces only the two-point events $x\leftrightarrow y$. Counting possible roots in clusters with large deviations and using translation invariance then bounds the probability that the origin belongs to a large cluster with an atypical weighted occupation measure. The volume asymptotic allows us to condition on $V_\lambda$, and tightness of the volume and spatial range removes the cutoffs.
\item We then identify the weighted measure on the limiting resistance tree. Boundedness of the weights makes every subsequential limit absolutely continuous with respect to the tree's mass measure. Almost-everywhere injectivity of the spatial map (Lemma~\ref{lem:singleton}) therefore identifies this limit from its spatial image, proving Theorem~\ref{thm:pattern}(ii).
\end{enumerate}

Section~\ref{sec:ctwalk} then applies the resistance-form invariance principle in~\cite{Croydon-rf} to the converging resistance metrics and measures. The counting measure gives the continuous-time walk with rate one along each open edge (i.e.\ the variable-speed random walk). The pattern theorem allows us to replace counting measure by normalized degree measure, giving the walk with mean-one holding times (i.e.\ the constant-speed random walk). Removing these holding times by the law of large numbers proves the discrete-time limit.

For local times, Section~\ref{sec:fine} uses the lower bounds on ball volumes in~\cite[Eq.~(6.3)]{BRH} to bound the number of small balls needed to cover the cluster. This verifies Noda's criterion \cite[Thm.~1.10]{Noda} for joint convergence of walks and local times, see also \cite{Noda-collisions} for collision measures. The cover-time convergence then follows from \cite{ACMM}. For heat kernels and mixing times, convergence of the compact measured resistance spaces suffices; see \cite[Cor.~8.30]{Noda-collisions} and the argument of~\cite[Thm.~1.4 and Prop.~3.2]{CHK12}, respectively. In particular, these continuous-time results do not use the pattern theorem; the discrete-time local-time result in Corollary~\ref{rem:disclt} also uses the degree-measure convergence, and the collision result of Section \ref{ssec:collisions} uses the squared degree-measure convergence.

\section{Notation and results from the literature}\label{sec:imports}

In this section, we summarise various geometric and analytic results from the literature that we will need in our proof. To start with defining the metrics of interest, for vertices $u,v\in\Cz$, we write $\dch(u,v)$ for the least number of open bonds joining $u$ to $v$; and $\dre(u,v)$ for the effective resistance from $u$ to $v$ corresponding to unit conductances on open edges, given by the variational formula in Section~\ref{ssec:resforms}.  We also note that Hypothesis \textup{(A)} gives the two-sided bound
\begin{equation}\label{eq:twosided}
c_\tau\,(1\vee\abs x)^{2-d}\ \le\ \tau(x)\ \le\ C_\tau\,(1\vee\abs x)^{2-d},\qquad \forall x\in\Z^d.
\end{equation}
We further highlight that the distances in~\cite[\S6]{BRH} are similarly regularized as $d+\mathbf1_{\{x\ne y\}}$. (For both chemical and resistance distance this changes the rescaled values by $O(r^{-2})$ and does not affect the GHPf limits.)

\subsection{Geometric results}

The following theorem collects previously known results about the size and asymptotic structure of the percolation cluster. Recall $v_r=\Cvo r^4$, $V_\lambda=\{|\Cz|\ge\lambda v_r\}$, and the measured spatial tuple $\mathbf K_r$ defined before Theorem~\ref{thm:discrete}. The volume asymptotic in (i) below was proved for nearest-neighbour percolation in sufficiently high dimensions by Hara and Slade \cite[Thm.~1.1]{HS-II}. Under the present hypotheses we use \cite[Thm.~1.6]{BRH}. The spatial limit in (ii) is its rGHPf
strengthening, \cite[Thm.~6.1]{BRH}, with $\#=\mathrm{res}$. The sharp intrinsic one-arm asymptotic in (iii) is \cite[Cor.~1.8]{BRH}; the earlier bounds of Kozma and Nachmias \cite[Thms.~1.2--1.3]{KN} give $\PR(H\ge u)\asymp u^{-1}$. The extension in~\cite[Thm.~1.12]{BRH} covers all models satisfying \textup{(A)} and \textup{(B)}.

\begin{theorem}[{\cite[Thm.~1.1]{HS-II}; \cite[Thms.~1.6, 1.12, 6.1, Cor.~1.8]{BRH}}]\label{thm:BRH}
Assume $d>6$, \textup{(A)} and \textup{(B)}.
\begin{enumerate}[(i)]
\item There exists a constant $C_{\mathrm{prob}}>0$ such that, for every $\lambda>0$, as $r\to\infty$,
\[ C_{\mathrm{prob}}r^2\,\PR\big(\abs{\Cz}\ge\lambda \Cvo r^4\big) \longrightarrow\lambda^{-1/2}.\]
\item For every $\lambda>0$, conditionally on $V_\lambda$, as $r\to\infty$,
\[\mathbf K_r={\Big(\Cz,\ \tfrac{\dre}{\Cre r^2},\ \tfrac{\mu}{\Cvo r^4},\ \tfrac{\iota}{r},\ 0\Big)}\ \wto\ {(\Tlim,d_\Tlim,\mu_\Tlim,\Phi,o)}\]
under $\NM(\,\cdot\mid\mu_\Tlim(\Tlim)\ge\lambda)$, in the rooted Gromov--\allowbreak Hausdorff--\allowbreak Prokhorov-function (rGHPf) topology.
\item There exists a constant $C_{\mathrm{ca}}>0$ such that, as $u\to\infty$,
\[ \PR(H\ge u)\sim C_{\mathrm{ca}}\,u^{-1}.\]
\end{enumerate}
\end{theorem}

\subsection{GHP topologies and spatial maps}

For a measurable map $h:X\to Y$ and a finite measure $\beta$ on $X$, its \emph{pushforward} $h_*\beta$ is the measure on $Y$ defined by
\[ (h_*\beta)(B)=\beta(h^{-1}(B)),\]
for all measurable $B\subseteq Y$. The same notation applies to finite signed measures. The arrow $\xrightarrow{\mathrm w}$ denotes weak convergence of finite measures, that is, convergence of their integrals against continuous bounded functions.

For compact rooted metric-measure spaces $\mathcal X_i=(X_i,d_i,\mu_i,o_i)$ with finite Borel measures, the rooted GHP distance is
given by
\begin{equation}\label{eq:defGHP}
 \inf_{Z,\psi_1,\psi_2}\big\{
 d_H^Z(\psi_1X_1,\psi_2X_2)
 +d_P^Z((\psi_1)_*\mu_1,(\psi_2)_*\mu_2)
 +d_Z(\psi_1o_1,\psi_2o_2)\big\},
\end{equation}
where the infimum runs over all isometric embeddings $\psi_i:X_i\to Z$ into a common compact metric space $Z$. Here, $d_H^Z(A,B)=\inf\{\varepsilon>0: A\subseteq B^\varepsilon,\ B\subseteq A^\varepsilon\}$, where $A^\varepsilon=\{z:d_Z(z,A)<\varepsilon\}$, gives the usual Hausdorff distance on $Z$, and $d_P^Z(\alpha,\beta)$ is the Prokhorov distance on $Z$, namely, the infimum of $\varepsilon>0$ such that $\alpha(A)\le\beta(A^\varepsilon)+\varepsilon$ and $\beta(A)\le\alpha(A^\varepsilon)+\varepsilon$  for every Borel $A$. (For the particular choice of definition, we follow the convention of \cite[\S6]{BRH}; replacing the sum by a maximum in \eqref{eq:defGHP} produces a metric with the same topology.)

For continuous spatial maps $f_i:X_i\to\R^d$, the rooted GHPf distance of \cite[\S6]{BRH} adds, inside the infimum at \eqref{eq:defGHP}, the term
\[ \Delta_Z(f_1,f_2):= d_H^{Z\times\R^d}(\Gamma_1,\Gamma_2),\qquad \Gamma_i=\{(\psi_i x,f_i(x)):x\in X_i\},\]
with the maximum product metric on $Z\times\R^d$.

The rooted GHP and GHPf distances are pseudometrics on the corresponding spaces and become metrics on their equivalence classes. In particular, two rooted measured spaces are equivalent if there is a surjective isometry $h:X_1\to X_2$ with $h(o_1)=o_2$ and $h_*\mu_1=\mu_2$; for spatial spaces we also require $f_2\circ h=f_1$. Convergence in rooted GHP or rooted GHPf means that the corresponding distance tends to zero.

\subsection{Properties of the limiting spatial tree}

We next collect properties of the limiting measured spatial tree that we use below.

\begin{theorem}[Properties of the limiting measured spatial tree]
\label{thm:limitproperties}
Under the canonical measure $\NM$, the following properties hold
\cite{Aldous,LeGall}.
\begin{enumerate}[(i)]
\item\emph{Tree and mass measure.}
The tree $\Tlim$ is almost surely compact. Its mass measure $\mu_\Tlim$ is nonatomic and has full support.
\item\emph{Mass and radius tails.}
Scaling gives, for $\lambda,s>0$,
\begin{gather*}
 \NM(\mu_\Tlim(\Tlim)\ge\lambda)
 =\lambda^{-1/2}\NM(\mu_\Tlim(\Tlim)\ge1),\\
 \NM(\mathrm{rad}(\Tlim,o)>s)
 =s^{-1}\NM(\mathrm{rad}(\Tlim,o)>1).
\end{gather*}
In particular, these tail identities imply that the mass and radius distributions have no atoms at positive values.
\end{enumerate}
\end{theorem}

\subsection{Resistance forms and walk speeds}\label{ssec:resforms}

On a compact \emph{resistance metric space} equipped with a finite Borel measure $m$ of full support, the associated Dirichlet form is \emph{regular} (see \cite[Chapters 6 and 9]{Kigami}), and so admits an associated Hunt process (see \cite[\S2.1]{Croydon-rf}). The measure $m$ is called its \emph{speed measure}.

On the finite connected graph $\Cz$ with unit conductances, the Dirichlet form and effective resistance are given by
\[ \mathcal E(f,f)=\sum_{\{x,y\}\in E(\Cz)}(f(x)-f(y))^2,\]
\[ \dre(u,v)^{-1}=\min_{\substack{f(u)=1\\f(v)=0}}\mathcal E(f,f),\qquad \forall u\ne v.\]
The effective resistance is a metric on $\Cz$ \cite{Kigami}. Moreover, on this finite graph, full support is simply the condition
$m(\{x\})>0$ at every vertex, ensuring that the jump rates below are finite. The associated process has generator:
\[ \mathcal Lf(x)=\frac1{m(\{x\})}\sum_{y\sim x}(f(y)-f(x)).\]
In particular, its jump chain is a discrete-time simple random walk, and, at a vertex of positive degree, its
exponential holding time has mean
\begin{equation}\label{eq:holdingmean}
 \frac{m(\{x\})}{\deg(x)}.
\end{equation}
The counting measure $m=\mu$ gives the variable-speed walk $X^r$, which crosses each open bond at rate one. The degree measure $m=\mu_{\deg}$ gives the constant-speed walk of Section~\ref{sec:discrete}, with mean-one holding times.

A compact real tree with a finite full-support Borel measure is likewise a compact resistance metric space. Its resistance metric and speed
measure determine the associated Brownian motion \cite{Kigami,Croydon-rf}, with the normalization of Section~\ref{ssec:normalization}.

\section{The bulk pattern theorem}\label{sec:pattern}

The aim of this section is to prove Theorem \ref{thm:pattern}. The two parts of this are established in Sections \ref{sec:lln} and \ref{ssec:intrinsicmeasure}. Prior to this, we explain how to transfer between different volume conditionings.

\subsection{Conditioning on a volume interval}\label{sec:transfer}

The following consequence of joint convergence with the total mass will later allow us to transfer the geometric limit, the pattern theorem and the walk limits from $V_1$ to $W_\delta$.

\begin{corollary}[Change of volume conditioning]\label{cor:window}
\begin{enumerate}[(i)]
\item Let $Z_r$ take values in a separable metric space. Suppose that, under $V_1$,
\[ \left(Z_r,\frac{|\Cz|}{v_r}\right) \wto\bigl(Z,\mu_\Tlim(\Tlim)\bigr),\]
where the limiting mass has its distribution under $\NM(\cdot\mid\mu_\Tlim(\Tlim)\ge1)$. Then, for every $\delta>0$, the law of $Z_r$ under $W_\delta$ converges to the law of $Z$ conditioned on $\mu_\Tlim(\Tlim)\in[1,1+\delta]$. In particular, $\mathbf K_r$ converges under $W_\delta$ to $\NM(\cdot\mid\mu_\Tlim(\Tlim)\in[1,1+\delta])$. As $\delta\downarrow0$, this environment law converges to that of the unit-mass Brownian spatial tree. \item For any family $(B_r)_{r>0}$ of percolation events,
\[ \PR(B_r\mid V_1)\longrightarrow0  \quad\Longrightarrow\quad \PR(B_r\mid W_\delta)\longrightarrow0.\]
 for every $\delta>0$.
\end{enumerate}
\end{corollary}
\begin{proof}
For (i), condition the joint limit on $\{\mu_\Tlim(\Tlim)\in[1,1+\delta]\}$. This event has positive probability and its boundary has zero probability under $\NM(\cdot\mid\mu_\Tlim(\Tlim)\ge1)$, by Theorem~\ref{thm:limitproperties}(ii). Joint convergence therefore implies the asserted conditional convergence.

Let $(\Tlim^{(1)},d^{(1)},\mu^{(1)},\Phi^{(1)},o^{(1)})$ have the unit-mass Brownian spatial-tree law. Conditional on $\mu_\Tlim(\Tlim)=m$, Brownian scaling \cite{Aldous,LeGall} gives
\[ (\Tlim,d_\Tlim,\mu_\Tlim,\Phi,o) \overset{d}=\bigl(\Tlim^{(1)},m^{1/2}d^{(1)},m\mu^{(1)},                         m^{1/4}\Phi^{(1)},o^{(1)}\bigr).\]
As $\delta\downarrow0$, the three scaling factors tend to one uniformly for $m\in[1,1+\delta]$. For each fixed unit-mass tree, the displayed rescaled trees therefore converge to it in rGHPf, uniformly over that interval. Averaging over the conditional mass and the unit-mass tree proves the claimed environment limit.

For (ii), use $W_\delta\subset V_1$ and
\[ \PR(B_r\mid W_\delta)\le \frac{\PR(V_1)}{\PR(W_\delta)}\PR(B_r\mid V_1).\]
The probability ratio converges to $(1-(1+\delta)^{-1/2})^{-1}<\infty$ by Theorem~\ref{thm:BRH}(i), and thus the result follows.
\end{proof}

\subsection{The spatial law of large numbers}\label{sec:lln}

We prove Theorem~\ref{thm:pattern}(i) using the two-blob property \textup{(B)} and the geometric inputs of Section~\ref{sec:imports}. The notation for spatial occupation measures should be recalled from~\eqref{eq:spatialmeasures}.

\begin{proof}[Proof of Theorem~\ref{thm:pattern}(i)]
We first work under $V_\lambda$ for fixed $\lambda>0$. Put $g=\W-\Wb$. Expanding $g$ as a finite linear combination of
local-event indicators, hypothesis \textup{(B)} gives
\[ q(z):=\ES[g(0)g(z);\,0\cnctd z]=o(\tau(z))\]
as $|z|\to\infty$. Since $|g|\le\Wm$, summing \eqref{eq:twosided} over lattice annuli gives, for every fixed $a<\infty$,
\begin{equation}\label{eq:pair-sum-cancellation}
 \sum_{\|z\|_\infty\le ar}|q(z)|=o(r^2).
\end{equation}
Indeed, the sum over $|z|\le r_0$ is bounded independently of $r$, whereas the remaining sum is at most $\eta(r_0)\sum_{\|z\|_\infty\le ar}\tau(z)\le C_a\eta(r_0)r^2$, with $\eta(r_0)\to0$.

Next, fix $M\ge1$, and set
\[ \Lambda_r=[-r,r]^d\cap\Z^d,\qquad D_r=[-(M+1)r,(M+1)r]^d\cap\Z^d.\]
For a deterministic function $h:\R^d\to[-1,1]$, we consider the following sum over the distinct percolation clusters meeting $D_r$:
\[ Z_r(h):=\sum_C       \left(\sum_{x\in C\cap D_r}g(x)h(x/r)\right)^2.\]
The intersections of these clusters with $D_r$ partition $D_r$, so the sum has finitely many nonnegative terms. Translation invariance and \eqref{eq:pair-sum-cancellation} give, uniformly over such $h$,
\begin{equation}\label{eq:all-cluster-second-moment}
\begin{aligned}
 \ES[Z_r(h)]
 &=\sum_{x,y\in D_r}h(x/r)h(y/r)q(y-x)\\
 &\le |D_r|\sum_{\|z\|_\infty\le2(M+1)r}|q(z)|
   =o(r^{d+2}).
\end{aligned}
\end{equation}

We will now define `bad' clusters in terms of a certain norm that allows us to measure how far the sum of $g$ over the cluster deviates from 0. In particular, let $\mathcal H$ be the functions $h:\R^d\to\R$ with $\|h\|_\infty\le1$ and Lipschitz constant at most one for $\|\cdot\|_\infty$, and write
\[ \|\sigma\|_{\mathrm{BL}} :=\sup_{h\in\mathcal H}\left|\int h\,d\sigma\right|\]
for a finite signed measure $\sigma$. (Here, BL means `bounded Lipschitz'.) This norm is clearly invariant under spatial translations. For $\varepsilon>0$ and $K>\lambda$ fixed, call a full cluster $C$ bad if
\[ \lambda v_r\le|C|\le Kv_r,\qquad \operatorname{diam}_\infty C\le Mr,\qquad \left\|\frac1{v_r}\sum_{x\in C}g(x)\delta_{x/r}       \right\|_{\mathrm{BL}}>\varepsilon.\]
Badness is a translation-invariant property of a cluster and its
surrounding configuration. A bad cluster meeting $\Lambda_r$ is
contained in $D_r$.

By Arzel\`a--Ascoli, the restrictions of $\mathcal H$ to $[-M-1,M+1]^d$ have a finite net in the uniform norm with accuracy $\varepsilon/[2K(1+\Wm)]$. Choose its representatives $h_1,\ldots,h_N\in\mathcal H$, independently of $r$. The total variation of the signed measure of a bad cluster is at most $K\Wm$. Hence, for every bad cluster meeting $\Lambda_r$, some $j$ satisfies
\[ \left|\sum_{x\in C}g(x)h_j(x/r)\right| >\frac{\varepsilon v_r}{2}.\]
Each such cluster contains at most $Kv_r$ possible roots. Writing $C(x)$ for the full cluster containing $x$, we therefore have the pointwise bound
\[  \sum_{x\in\Lambda_r}\ind_{\{C(x)\text{ is bad}\}} \le\frac{4K}{\varepsilon^2v_r}       \sum_{j=1}^N Z_r(h_j).\]
Taking expectations and using translation invariance, \eqref{eq:all-cluster-second-moment}, and $v_r\asymp r^4$, gives
\[ \PR(\Cz\text{ is bad}) \le\frac{4K}{\varepsilon^2v_r|\Lambda_r|}          \sum_{j=1}^N\ES[Z_r(h_j)] =o(r^{-2}).\]
(All constants and the net are fixed before $r\to\infty$.)

By Theorem~\ref{thm:BRH}(i), $\PR(V_\lambda)\asymp r^{-2}$ and
\[ \lim_{K\to\infty}\limsup_{r\to\infty} \PR(|\Cz|>Kv_r\mid V_\lambda)=0.\]
Theorem~\ref{thm:BRH}(ii) also gives tightness of the rescaled spatial diameter under this conditioning. Since
\[\begin{aligned}
 &\PR\bigl(\|\nu_r^{\W}-\Wb\nu_r\|_{\mathrm{BL}}        >\varepsilon\mid V_\lambda\bigr)\\
 &\quad\le\frac{\PR(\Cz\text{ is bad})}{\PR(V_\lambda)}       +\PR(|\Cz|>Kv_r\mid V_\lambda)       +\PR(\operatorname{diam}_\infty\Cz>Mr\mid V_\lambda),\end{aligned}\]
first letting $r\to\infty$ and then $K,M\to\infty$ gives
\begin{equation}\label{eq:spatial-bl-cancellation}
 \|\nu_r^{\W}-\Wb\nu_r\|_{\mathrm{BL}}
 \longrightarrow0
 \qquad\text{in }\PR(\,\cdot\mid V_\lambda)\text{-probability}.
\end{equation}

The bounded-Lipschitz distance metrizes weak convergence of finite nonnegative measures. Since the measure coordinate of Theorem~\ref{thm:BRH}(ii) gives $(\mathbf K_r,\nu_r)\Rightarrow(\mathbf K,\nu)$, \eqref{eq:spatial-bl-cancellation} and Slutsky's theorem yield
\[ (\mathbf K_r,\nu_r,\nu_r^{\W}) \Rightarrow(\mathbf K,\nu,\Wb\nu).\]
In particular, for every bounded continuous $f$, $\int f\,d(\nu_r^{\W}-\Wb\nu_r)\Rightarrow0$, hence this centered integral converges to zero in probability.

Corollary~\ref{cor:window}(i) transfers the joint convergence to $W_\delta$ and gives the unit-mass spatial tree as $\delta\downarrow0$. Its spatial mass measure is the ISE, so its weighted spatial measure is $\Wb$ times the ISE. This proves part (i), including the iterated limit.
\end{proof}

\subsection{Convergence in the resistance metric}\label{ssec:intrinsicmeasure}

To deduce part (ii) from the spatial convergence in part (i), we use almost-everywhere injectivity of the spatial map $\Phi$. We will prove this in all dimensions $d>4$. Recall that $\nu=\Phi_*\mu_\Tlim$.

\begin{lemma}[Almost-everywhere injectivity]\label{lem:singleton}
Let $d>4$. For $\NM$-almost every measured spatial tree, there is a Borel set $F\subseteq\T$ with $\mu_\Tlim(\T\setminus F)=0$ such that
\begin{equation}\label{eq:singleton}
 \Phi^{-1}(\{\Phi(u)\})=\{u\},\qquad \forall u\in F.
\end{equation}
Consequently, if $\alpha$ is a finite nonnegative Borel measure on $\T$ and $\Phi_*\alpha=c\,\Phi_*\mu_\Tlim$ for some $c\ge0$, then $\alpha=c\mu_\Tlim$.
\end{lemma}

\begin{proof}
The polar-set estimate of Dawson, Iscoe and Perkins~\cite{DIP}, in the form recorded in~\cite[Lem.~3.1(b)]{Croydon-spatial}, implies that the positive-time super-Brownian range avoids $0$ for $d>4$. Its Poisson decomposition into spatial trees \cite[Eq.~(3.3)]{Croydon-spatial} therefore gives 
\[ \NM\bigl(\Phi^{-1}(\{0\})\ne\{o\}\bigr)=0.\]
For $\lambda>0$, put $Q_\lambda=\NM(\cdot\mid\mu_\Tlim(\T)\ge\lambda)$. The rerooting identity \cite[Thm.~2.3]{LeGall-Weill}, whose normalized version for real-valued labels appears in~\cite[Prop.~4.9]{Marckert-Mokkadem}, applied with the factor  $\ind_{\{\mu_\Tlim(\T)\ge\lambda\}}/\mu_\Tlim(\T)$, shows that rerooting at a point sampled from $\mu_\Tlim/\mu_\Tlim(\T)$ and translating its spatial image to $0$ preserves $Q_\lambda$.

Let
\[ D:=\{u\in\T:\exists v\in\T\setminus\{u\},\ \Phi(u)=\Phi(v)\}.\]
For $\varepsilon>0$, put
\[ D_\varepsilon:=\{u\in\T:\exists v\in\T,\ d_\Tlim(u,v)\ge\varepsilon,                 \ \Phi(u)=\Phi(v)\},\]
so that $D=\cup_{j\ge1}D_{1/j}$. Each $D_\varepsilon$ is compact, so $D$ is Borel.\footnote{The text shows that $D$ is Borel in each fixed tree. To take expectations under $Q_\lambda$, we also need measurability as a function of the tree. For fixed $\varepsilon>0$, compactness of witnessing pairs under rGHPf convergence makes $\mu_\Tlim(D_\varepsilon)$ upper semicontinuous and the event $\{o\in D_\varepsilon\}$ closed. Since $D_{1/j}\uparrow D$, the quantity $\mu_\Tlim(D)$ and the event $\{o\in D\}$ are measurable.}
Rerooting and uniqueness at the root give
\[ \ES_{Q_\lambda}\!\left[\frac{\mu_\Tlim(D)}{\mu_\Tlim(\T)}\right] =Q_\lambda(o\in D)=0.\]
Taking $\lambda=1/n$, $n\ge1$, proves that $F=\T\setminus D$ has full mass and satisfies~\eqref{eq:singleton}, $\NM$-almost everywhere.

Finally, the Borel injection $\Phi|_F$ has a Borel image and inverse, and~\eqref{eq:singleton} gives $\Phi^{-1}(\Phi(F))=F$. The identity $\Phi_*\alpha=c\Phi_*\mu_\Tlim$ therefore implies $\alpha(\T\setminus F)=0$ and, by applying this inverse, $\alpha=c\mu_\Tlim$.
\end{proof}

\begin{remark}
For $d\ge8$, Lemma~\ref{lem:singleton} is not needed: in this case $\Phi$ is injective on all of $\T$ for $\NM$-almost every measured spatial tree~\cite[Prop.~3.5]{Croydon-spatial}, so one can take $F=\T$. Within the range $d>6$ considered here, the lemma is therefore only needed for $d=7$.
\end{remark}

\begin{proof}[Proof of Theorem~\ref{thm:pattern}(ii)]
Recall our assumption $\Wb>0$ and fix $\lambda>0$. The joint convergence in part (i) takes place in the product of the space of spatial measured resistance spaces and the space of finite measures on $\R^d$. Both are separable, so along any deterministic sequence of scales the Skorokhod representation theorem \cite[Thm.~6.7]{Billingsley} realizes it almost surely. Since $x\mapsto x/r$ is injective on $\Cz$, the counting measure $\mu$ and the weighted intrinsic measure $\mu_{\W}$ can be reconstructed from their spatial images $\nu_r$ and $\nu_r^{\W}$, respectively, so this representation preserves the law of the Prokhorov discrepancy $d_{P,r}^{\mathrm{res}}\left(\frac{\mu_{\W}}{\Wb v_r},\frac\mu{v_r}\right)$.

Let $\widehat\mu_r:=\mu/v_r$. By \cite[Lem.~7.3]{Croydon-rf}, there are a compact metric space $(M,d_M)$ and isometric embeddings $\jmath_r:(\Cz,\dre/(\Cre r^2))\to M$ and $\jmath:(\T,d_\Tlim)\to M$ such that
\[ d_H^M\bigl(\jmath_r(\Cz),\jmath(\T)\bigr)\longrightarrow0, \qquad (\jmath_r)_*\widehat\mu_r\weak\jmath_*\mu_\Tlim,\]
and, for $x_r\in\Cz$ and $u\in\T$,
\[ \jmath_r(x_r)\to\jmath(u)\ \Longrightarrow\ x_r/r\to\Phi(u).\]
Moreover, the normalized weighted measures satisfy
\[ 0\le\widehat\mu_{\W,r}:=\frac{\mu_{\W}}{\Wb v_r} \le\frac{\Wm}{\Wb}\widehat\mu_r.\]
Since $M$ is compact and the masses are bounded, the measures $(\jmath_r)_*\widehat\mu_{\W,r}$ are relatively compact. Since $(\jmath_r)_*\widehat\mu_{\W,r}\le(\Wm/\Wb)(\jmath_r)_*\widehat\mu_r$ and $(\jmath_r)_*\widehat\mu_r\weak\jmath_*\mu_\Tlim$, therefore, every subsequential limit $\alpha'$ satisfies $\alpha'\le(\Wm/\Wb)\,\jmath_*\mu_\Tlim$. In particular, $\alpha'(M\setminus\jmath(\T))=0$. Since $\jmath$ is a homeomorphism from $\T$ onto the closed set $\jmath(\T)$, the formula $\alpha(B):=\alpha'(\jmath(B))$, for Borel $B\subseteq\T$, defines a finite Borel measure $\alpha$ on $\T$ with $\jmath_*\alpha=\alpha'$ and $\alpha(B)\le(\Wm/\Wb)\,\jmath_*\mu_\Tlim(\jmath(B))=(\Wm/\Wb)\mu_\Tlim(B)$.

Fix such a subsequence and a bounded continuous $f:\R^d\to\R$. The function $f\circ\Phi\circ\jmath^{-1}$ is bounded and continuous on the compact set $\jmath(\T)$; by the Tietze extension theorem, it has a bounded continuous extension $g$ to $M$. Then
\[ \sup_{x\in\Cz}\bigl|f(x/r)-g(\jmath_r(x))\bigr|\longrightarrow0.\]
Indeed, otherwise there would be $\varepsilon>0$ and $x_r\in\Cz$ with $|f(x_r/r)-g(\jmath_r(x_r))|>\varepsilon$ along a further subsequence. By compactness and Hausdorff convergence, along a further subsequence $\jmath_r(x_r)\to\jmath(u)$ for some $u\in\T$; then $x_r/r\to\Phi(u)$, and both $f(x_r/r)$ and $g(\jmath_r(x_r))$ converge to $f(\Phi(u))$, a contradiction. Therefore, along the subsequence,
\[\begin{aligned} \int_\T f\circ\Phi\,d\alpha &=\lim_r\int_M g\,d(\jmath_r)_*\widehat\mu_{\W,r} =\lim_r\int_{\Cz} f(x/r)\,d\widehat\mu_{\W,r}(x)\\
 &=\int f\,d\nu =\int_\T f\circ\Phi\,d\mu_\Tlim.
\end{aligned}\]
The first equality follows from weak convergence to $\jmath_*\alpha$ and $g\circ\jmath=f\circ\Phi$; the second from the uniform approximation above and the boundedness of the masses; the third from part~(i); and the last from $\nu=\Phi_*\mu_\Tlim$. Thus $\Phi_*\alpha=\Phi_*\mu_\Tlim$. Since $\alpha\le(\Wm/\Wb)\mu_\Tlim$, the second part of Lemma~\ref{lem:singleton} gives $\alpha=\mu_\Tlim$. Every subsequential limit is therefore $\jmath_*\mu_\Tlim$, and $(\jmath_r)_*\widehat\mu_{\W,r}\weak\jmath_*\mu_\Tlim$.

Since $\jmath_r$ is an isometry onto its image, Prokhorov distances between measures on $\Cz$ coincide with those between their images in $M$. The triangle inequality therefore gives
\[ d_{P,r}^{\mathrm{res}}(\widehat\mu_{\W,r},\widehat\mu_r) \le d_P^M\bigl((\jmath_r)_*\widehat\mu_{\W,r},\jmath_*\mu_\Tlim\bigr)     +d_P^M\bigl((\jmath_r)_*\widehat\mu_r,\jmath_*\mu_\Tlim\bigr) \longrightarrow0.\]
Since the representation preserves the laws and the scale sequence was arbitrary, this proves convergence in probability under $V_\lambda$. Corollary~\ref{cor:window}(ii) transfers it to $W_\delta$. 
\end{proof}

\section{Random walk limits}\label{sec:ctwalk}

We first deduce the continuous-time walk limits from the convergence of the measured resistance spaces, using the resistance-form invariance principle~\cite{Croydon-rf}. We then apply the bulk pattern theorem to the degree measure and remove the exponential holding times to obtain the discrete-time limit.

\subsection{Continuous-time convergence}
\label{lem:croydonhyp}

We start by recalling the main results of \cite{Croydon-rf}.

\begin{proposition}[Compact resistance spaces]\label{prop:compactprocess}
Let $(F_n,R_n,m_n,o_n)$ and $(F,R,m,o)$ be compact resistance spaces with finite full-support speed measures, converging in rooted GHP. There exist isometric embeddings of $(F_n,R_n)$ and $(F,R)$ into a common compact metric space such that the associated processes, started at the roots, converge in law in $J_1$. If the spaces are equipped with continuous spatial maps $f_n$ and $f$, respectively, such that $(F_n,R_n,m_n,o_n,f_n)\to (F,R,m,o,f)$ in rGHPf, the intrinsic paths and their spatial images converge jointly in those embeddings.

For random environments converging in distribution, the conditional intrinsic path laws converge on every almost-sure convergent
representation, for suitable common embeddings. On a representation of the marked environments the spatial path laws converge as well;
averaging gives spatial path convergence jointly with the environment.
\end{proposition}
\begin{proof}
See \cite[Theorems 1.2 and 7.1]{Croydon-rf} for the case of deterministic spaces. The adaptation to random spaces is immediate, with the annealed result appearing as \cite[Theorem 7.2]{Croydon-rf}.
\end{proof}

This result can be applied in our setting to yield the following.

\begin{corollary}[Variable speed random walk, resistance metric-space form]\label{thm:tree}
Assume $d>6$, \textup{(A)} and \textup{(B)}. Let $X^r$ be the variable-speed continuous-time walk on $\Cz$ (unit conductances, speed measure $\mu$) started at $0$, conditioned on $V_\lambda$, for fixed $\lambda>0$. Then, as $r\to\infty$,
\[ \Big(\Cz,\ \tfrac{\dre}{\Cre r^2},\ \tfrac{\mu}{\Cvo r^4},\ 0;\ \big(X^r_{a_rt}\big)_{t\ge0}\Big)\ \wto\
\big(\Tlim,d_\Tlim,\mu_\Tlim,o;\ (X_t)_{t\ge0}\big)\]
in the following sense. The rooted measured resistance spaces
\[ \mathbf E_r=\left(\Cz,\frac{\dre}{\Cre r^2},\frac\mu{v_r},0\right),
 \qquad \mathbf E=(\Tlim,d_\Tlim,\mu_\Tlim,o)\]
are the environments; they are obtained from $\mathbf K_r,\mathbf K$ by forgetting the spatial maps. Their laws converge in rooted GHP.
On every representation on which $\mathbf E_r\to\mathbf E$ almost surely, the conditional law of $(X^r_{a_rt})_{t\ge0}$ given
$\mathbf E_r$ converges almost surely to the law of $X$ given $\mathbf E$, in the Skorokhod $J_1$ topology after common isometric
embeddings, as in \cite[Thm.~1.2]{Croydon-rf}. The same conclusion holds when conditioning on $W_\delta$, with the corresponding limiting law of Section~\ref{ssec:normalization}.
\end{corollary}

\begin{proof}[Proof of Corollary~\ref{thm:tree} and Theorem~\ref{thm:space}]
The geometric input is exactly the resistance case of \cite[Thm.~6.1]{BRH}, recorded in Theorem~\ref{thm:BRH}(ii):
\begin{equation}\label{eq:resGHP}
 \left(\Cz,\frac{\dre}{\Cre r^2},\frac\mu{\Cvo r^4},\frac\iota r,0\right) \Rightarrow(\Tlim,d_\Tlim,\mu_\Tlim,\Phi,o)
\end{equation}
in rGHPf under $V_\lambda$, and under $W_\delta$ by Corollary~\ref{cor:window}(i). The left-hand side is $\mathbf K_r$.

The finite networks and the compact limiting tree are compact resistance spaces with finite full-support measures, as recalled in
Section~\ref{ssec:resforms}. The rescaled energy and speed measure are $\Cre r^2\mathcal E$ and $\mu/v_r$, so the generator is
\[  \mathcal L_r f(x)=\Cre\Cvo r^6
       \sum_{y\sim x}\bigl(f(y)-f(x)\bigr). \]
Thus its process is $X^r_{a_rt}$. Proposition~\ref{prop:compactprocess} gives the intrinsic conditional convergence and, retaining the spatial maps and $\mathbf K_r$, the joint annealed convergence of Theorem~\ref{thm:space}.
\end{proof}

\subsection{The degree measure and the discrete clock}\label{sec:discrete}

In this section, we consider conditioning on $V_\lambda$ or $W_\delta$, with the corresponding limiting law. For every $x\in\Z^d$, let $\mathbf W(x)$ be the number of open bonds incident to $x$. This is a bounded translation-covariant local functional, and on $\Cz$ it equals $\deg_{\Cz}(x)$. We apply Theorem~\ref{thm:pattern} to this weight, with
\[ \Wb=\ES_{\iic}[\deg_{\Cz}(0)],\qquad
 \mu_{\deg}=\sum_{x\in\Cz}\deg_{\Cz}(x)\delta_x.\]
Under every conditioning $0\leftrightarrow x$ with $x\ne0$, the origin has at least one open incident bond. The point-to-point IIC limit
therefore gives $\deg_{\Cz}(0)\ge1$ almost surely under $\iic$. Thus $1\le\Wb\leq  2d$, the upper bound following from the bounded lattice degree. The measure $\mu_{\deg}$ has full support on our conditioned clusters, which have at least two vertices for all sufficiently large $r$.

By \eqref{eq:holdingmean}, $X^r$ has mean holding time $1/\deg_{\Cz}(x)$ at $x$. Let $Z$ be the continuous-time walk with mean-one exponential holding times; both walks have discrete-time simple random walk $S$ as their jump chain. The time scales are $a_r=\Cre\Cvo r^6$ for $X^r$, $\Wb a_r$ for $Z$, and $v_r^{3/2}$ for $S$, where $v_r=\Cvo r^4$. The ratio $v_r^{3/2}/(\Wb a_r)=\theta$ accounts for the limiting clock $X_{\theta t}$ in Theorem~\ref{thm:discrete}.

With $\mu$ denoting counting measure, part (ii) of Theorem~\ref{thm:pattern} gives, in its resistance-metric notation,
\[ d_{P,r}^{\mathrm{res}}\left(\frac{\mu_{\deg}}{\Wb v_r},\frac\mu{v_r}\right) \longrightarrow0\quad\text{in probability}.\]
The tuples with these two measures have the same metric, root and spatial map. Their rGHPf distance is therefore at most the displayed
Prokhorov distance. Hence, Slutsky's theorem and \eqref{eq:resGHP} yield
\begin{equation}\label{lem:degGHP}
 \left(\Cz,\frac{\dre}{\Cre r^2},\frac{\mu_{\deg}}{\Wb v_r},\frac\iota r,0\right)
 \wto(\Tlim,d_\Tlim,\mu_\Tlim,\Phi,o),
\end{equation}
jointly with $\mathbf K_r$, the left-hand side of \eqref{eq:resGHP}.

\begin{proof}[Proof of Theorem~\ref{thm:discrete}]
For the degree weight, $\mu_{\W}(\{x\})=\deg_{\Cz}(x)$. Equation~\eqref{eq:holdingmean} therefore identifies the unscaled degree-speed process as $Z$, with mean-one exponential holding times. Conditional on the cluster, we can construct $Z$ from the jump chain $S$ using independent mean-one exponential variables, independent of $S$.

The rescaled resistance and speed measure on the left of \eqref{lem:degGHP} have associated process $(Z_{\Wb a_rt})_{t\ge0}$:
the resistance rescaling multiplies the energy by $\Cre r^2$, and the measure rescaling multiplies the generator by a further $\Wb v_r$.
The limiting tree on the right carries $X$. Proposition~\ref{prop:compactprocess} therefore gives, jointly with $\mathbf K_r$,
\begin{equation}\label{eq:csrwlimit}
 (Z_{\Wb a_rt}/r)_{t\ge0}\wto(\Phi(X_t))_{t\ge0}.
\end{equation}

Next, let $T_0=0$ and, for $k\ge1$, let $T_k$ be the $k$th jump time of the unscaled process $Z$. Thus $T_k-T_{k-1}$ are independent mean-one exponential variables and $S_k=Z_{T_k}$. The functional law of large numbers gives
\[\sup_{k\le T v_r^{3/2}}|T_k-k|/v_r^{3/2}\to0\]
in probability. Indeed, conditional on the environment, $T_k-k$ is a sum of independent centered variables of variance one, so its variance is $k$. Kolmogorov's maximal inequality (see \cite[Lemma 4.15]{Kall}, for example) can therefore be applied to deduce the result.

Recall $v_r=\Cvo r^4$ and $a_r=\Cre\Cvo r^6$. Define
$Y_r(t)=Z_{\Wb a_rt}/r$ and $\lambda_r(t)=T_{\lfloor tv_r^{3/2}\rfloor}/(\Wb a_r)$.
Then
\[ r^{-1}S_{\lfloor tv_r^{3/2}\rfloor}=Y_r(\lambda_r(t)),\]
and the clock law of large numbers gives $\lambda_r(t)\to\theta t$ uniformly on compact time intervals, where
\begin{equation}\label{eq:clock}
 \theta=\frac{v_r^{3/2}}{\Wb a_r}       =\frac{\Cvo^{1/2}}{\Cre\Wb}.
\end{equation}
Slutsky's theorem gives joint convergence of the environment, $Y_r$ and $\lambda_r$, since the limiting clock is deterministic. By \eqref{eq:csrwlimit}, the limiting path is $\Phi(X)$ and is continuous. Thus $J_1$ convergence is locally uniform, and uniform continuity of the limit on compact intervals gives $Y_r\circ\lambda_r\Rightarrow(t\mapsto\Phi(X_{\theta t}))$. This proves Theorem~\ref{thm:discrete}, jointly with the environment, under either volume conditioning.
\end{proof}

\begin{proof}[Proof of Corollary~\ref{cor:ise}]
The preceding proofs of Corollary~\ref{thm:tree} and Theorems~\ref{thm:space} and~\ref{thm:discrete} give the fixed-$\lambda$ and fixed-$\delta$ assertions, jointly with the environment. It remains to let $\delta\downarrow0$.

Write $(\Tlim^{(1)},d^{(1)},\mu^{(1)},\Phi^{(1)},o^{(1)})$ for the unit-mass Brownian spatial tree, in the normalization of Section~\ref{ssec:normalization}. Let $X^{(1)}$ be its Brownian motion started at $o^{(1)}$, with speed measure $\mu^{(1)}$. Use the conditional tree scaling from the proof of Corollary~\ref{cor:window}(i): given total mass $m$, the metric, measure and spatial map of this unit-mass tree are multiplied by $m^{1/2}$, $m$ and $m^{1/4}$, respectively. Multiplying resistance by $m^{1/2}$ divides the resistance form by $m^{1/2}$. Multiplying its speed measure by $m$ then divides the generator by $m^{3/2}$. Consequently the conditional spatial limits are
\[ \left(m^{1/4}\Phi^{(1)}(X^{(1)}_{t/m^{3/2}})\right)_{t\ge0} \quad\text{and}\quad \left(m^{1/4}\Phi^{(1)}(X^{(1)}_{\theta t/m^{3/2}})\right)_{t\ge0},\]
for continuous time at speed $a_r$ and discrete time at speed $v_r^{3/2}$, respectively; the constant $\theta=v_r^{3/2}/(\Wb a_r)$ is given by \eqref{eq:clock}.

Couple the limits for $m\in[1,1+\delta]$ using the same unit-mass tree and diffusion. The environment convergence was proved in Corollary~\ref{cor:window}(i). The displayed time changes converge locally uniformly to $t$ and $\theta t$, uniformly in this mass interval. Continuity of the diffusion and spatial map therefore gives the intrinsic and spatial path limits jointly with the environments. Averaging over the conditional mass law proves the iterated limit.

Finally, $(\Phi^{(1)})_*\mu^{(1)}$ is the occupation measure of the unit-duration Brownian-snake head, which is the ISE \cite{LeGall}, with the spatial normalization fixed in Section~\ref{ssec:normalization}. This identifies the limiting measure and proves the iterated joint limit.
\end{proof}

\section{Fine properties: local times, cover times, mixing times and collision local times}\label{sec:fine}

In this section, we derive various additional random walk-related limits, as introduced in Theorem \ref{thm:fine-intro}. As a principal additional input for the local time and collision measure convergence, we require a small-scale entropy estimate (see Section \ref{ssec:msLMB}), which we deduce from the
quantitative chemical-ball bound of \cite[Eq.~(6.3)]{BRH}. Its triangle-condition hypothesis follows from \textup{(A)}. Cover time convergence then follows from \cite{ACMM}. Heat kernels and mixing times require only compact resistance-space convergence.

Throughout this section, write
\[
 \widehat\mu_r:=\frac\mu{v_r},\qquad  \widehat R:=\frac{\dre}{\Cre r^2},\qquad v_r=\Cvo r^4. \]
These are the rescaled counting measure and resistance metric in \eqref{eq:resGHP}; the walk is run at speed $a_r=\Cre\Cvo r^6$.

For a metric space $(F,R)$, $B_R(x,u)$ denotes the open ball, and $N(F,R,u)$ is the smallest number of open balls of radius $u$, {with centers in $F$}, needed to cover $F$. The chemical balls in the imported bound below are closed graph balls; we use a smaller radius when comparing the two. {Noda \cite[Assumption~1.9(iii)]{Noda} uses covering numbers defined with closed balls}, which are no larger than our open-ball covering numbers, so our bounds imply his entropy condition.

\subsection{Intrinsic lower mass bounds}\label{ssec:msLMB}

Lower mass bounds prevent parts of a cluster from carrying arbitrarily little volume and are used to establish convergence of its support. Such a bound for chemical balls is proved in~\cite[Lem.~6.5]{BRH}, as an input to GHPf convergence. (In our proof below, we write $B_{\mathrm{chem}}(x,t)=\{y\in\Cz:\dch(x,y)\le t\}$.) Here we use the quantitative estimate of~\cite[Eq.~(6.3)]{BRH} and the exact inequality $\dre\le\dch$ to obtain an intrinsic bound for resistance balls. The scale $u^2/\log(1/u)$ of the following result is already noted in \cite[Rem.~6.8]{BRH}. Summing over dyadic radii gives the simultaneous bound below under both volume conditionings. As noted above, its role is to control covering numbers and hence verify the entropy condition for local-time convergence.

\begin{lemma}[Intrinsic lower mass bounds]\label{thm:msLMB}
Fix one of $V_\lambda$ or $W_\delta$, with its parameter positive and fixed. For every $\eta>0$ there are deterministic $c,M>0$ and
$0<u_0\le e^{-1}$, depending on the conditioning and on $\eta$, such that, for all sufficiently large $r$, the following bounds hold simultaneously with conditional probability at least $1-\eta$:
\[\widehat\mu_r(\Cz)\le M,\qquad\inf_{x\in\Cz}\widehat\mu_r(B_{\widehat R}(x,u)) \ge \frac{cu^2}{\log(1/u)}\qquad(0<u\le u_0).\]
On this event the covering numbers satisfy $N(\Cz,\widehat R,u)\le C u^{-2}\log(1/u)$ for $0<u\le u_0$, with deterministic $C$.
\end{lemma}

\begin{proof}
Write $E_r$ for the conditioning event. By Theorem~\ref{thm:BRH}(i), $r^2\PR(E_r)\to q_E\in(0,\infty)$. The conditioning gives a positive lower volume cutoff, and the volume tail lets us choose $0<a<A$ such that
\[  \mathcal A_r:=\{ar^4\le|\Cz|\le Ar^4\},\qquad  \PR(\mathcal A_r\mid E_r)\ge1-\eta/2 \]
for all sufficiently large $r$.

We use the quantitative bound in \cite[Eq.~(6.3), proof of Lem.~6.5]{BRH}: for $R\ge1$, $\kappa_0>1$, $0<v,\zeta<1$ and $\zeta\le c_0v^2$,
\[  \PR\left(\exists x\in\Cz:\ |B_{\mathrm{chem}}(x,vR^2)|\le\zeta R^4,                    \ R^4\le|\Cz|\le\kappa_0R^4\right) \le\frac{C_0\kappa_0}{\zeta vR^2}e^{-c_1v^2/\zeta}.\]
Since $\dre\le\dch$, the closed chemical ball of radius $\Cre u r^2/2$ lies in the open $\widehat R$-ball of radius $u$. In the preceding estimate set
\[ R=a^{1/4}r,\qquad \kappa_0=A/a,\qquad v=\frac{\Cre u}{2\sqrt a},\qquad \zeta=\frac{\Cvo bu^2}{a}.\]
Choose $u_0\le e^{-1}$ and $b_*>0$ small enough that the hypotheses hold for all $0<u\le u_0$ and $0<b\le b_*$; here $\zeta/v^2$ is a constant times $b$. For all sufficiently large $r$, division by $\PR(E_r)\ge(q_E/2)r^{-2}$ gives
\begin{equation}\label{eq:BRHmass}
 \PR\left(\mathcal A_r\cap
 \left\{\inf_x\widehat\mu_r(B_{\widehat R}(x,u))\le bu^2\right\}
       \,\middle|\,E_r\right)
 \le\frac{C}{bu^3}e^{-\kappa/b},
\end{equation}
uniformly over these $u,b$, where $C,\kappa>0$ depend on the volume bounds $a,A$ and the conditioning.

Put $L(u)=\log(1/u)$ and $u_j=2^{-j}u_0$. Apply \eqref{eq:BRHmass} with $b=\beta/L(u_j)$, where $0<\beta\le b_*$. The union bound over $j\ge0$ is
\[ \frac C\beta\sum_{j\ge0}L(u_j)u_j^{\kappa/\beta-3}.\]
Since $L(u_j)\ge1$, the ratio of consecutive summands is bounded by $(1+\log2)2^{3-\kappa/\beta}$, which is at most $1/2$ for small $\beta$. The sum is therefore at most $2C\beta^{-1}L(u_0)u_0^{\kappa/\beta-3}$, which tends to zero as $\beta\downarrow0$. Choose $\beta$ so this is at most $\eta/2$. On the remaining part of $\mathcal A_r$, for $u_j\le u<2u_j$ we have $L(u_j)\le L(u)+\log2\le2L(u)$, and hence
\[ \widehat\mu_r(B_{\widehat R}(x,u)) \ge\frac{\beta u_j^2}{L(u_j)} \ge\frac{\beta u^2}{8L(u)} \qquad(x\in\Cz,\ 0<u\le u_0).\]
This proves the mass bounds with $c=\beta/8$ and $M=A/\Cvo$. Finally, a maximal $u$-separated set covers the cluster by open radius-$u$ balls, while its open radius-$u/2$ balls are disjoint. Each has mass at least $cu^2/(8L(u))$, giving the stated covering bound with $C=8M/c$.
\end{proof}

\subsection{Local times and cover times}

In this section, we check part (i) and (ii) of Theorem \ref{thm:fine-intro}. The space $M_{L,c}$ of {Andriopoulos, Croydon, Margarint and M\'enard} \cite[\S5.1]{ACMM} records a compact rooted metric measure space together with the conditional law of its process and local times. Write $\mathsf Q_r$ for the law, given the cluster, of $((X^r_{a_rt})_{t\ge0},L^r)$, where
\[ L_t^r(x)=\frac1{\Cre r^2}\int_0^{a_rt}\mathbf1_{\{X_v^r=x\}}\,dv.\]
Write $\mathsf Q$ for the corresponding law of $(X,L)$ given the limiting measured tree, with local times normalized relative to $\mu_\Tlim$:
\[ \int_\Tlim f(\xi)L_t(\xi)\,\mu_\Tlim(d\xi)=\int_0^t f(X_s)\,ds\]
for every bounded Borel function $f$.

Convergence in $M_{L,c}$ is characterized by \cite[Lem.~6.1]{ACMM}: for a convergent deterministic sequence there are root-preserving isometric embeddings $\jmath_r,\jmath$ into a common compact space $(M,d_M)$ under which the spaces converge in Hausdorff distance, the measures converge weakly, and the conditional laws admit a coupling with $J_1$ convergence of the embedded paths and, for every $T<\infty$,
\[ \lim_{\delta\downarrow0}\limsup_{r\to\infty} \sup_{\substack{x\in\Cz,\,\xi\in\Tlim\\ d_M(\jmath_r x,\jmath\xi)\le\delta}} \sup_{t\le T}|L_t^r(x)-L_t(\xi)|=0 \quad\text{almost surely}.\]
The space is separable \cite[proof of Cor.~1.3]{ACMM}, so convergence in distribution of its random elements admits a Skorokhod representation.

\begin{theorem}[Local times]\label{thm:fine}
Under each of $V_\lambda$ and $W_\delta$, with the corresponding limiting environment law,
\[  (\Cz,\widehat R,\widehat\mu_r,0,\mathsf Q_r)  \wto(\Tlim,d_\Tlim,\mu_\Tlim,o,\mathsf Q) \qquad\text{in }M_{L,c}.\]
\end{theorem}
\begin{proof}

We use the compact form of Noda's random-space theorem \cite[Thm.~1.10]{Noda}, as described in \cite[Rem.~6.2]{ACMM}. The finite networks and the limiting compact resistance tree have finite full-support measures, and compact GHP convergence follows from \eqref{eq:resGHP} and its volume-conditioned versions. The finite-network local times are continuous. Their normalization is checked by
\[ \sum_{x\in\Cz}f(x)L_t^r(x)\widehat\mu_r(\{x\}) =\frac1{a_r}\int_0^{a_rt}f(X_v^r)\,dv =\int_0^t f(X_{a_rs}^r)\,ds.\]
It remains to check the metric-entropy condition. Fix $\alpha\in(0,1/2)$ and write $E_r$ for the conditioning event. For every $\eta>0$, Lemma~\ref{thm:msLMB} supplies deterministic $C,u_0>0$ such that, for all large $r$, with conditional probability at least $1-\eta$,
\[ N(\Cz,\widehat R,u)\le Cu^{-2}\log(1/u)\le Cu^{-3} \qquad(0<u\le u_0).\]
On this event, for $2^{-K}\le u_0$,
\[ \sum_{k\ge K}N(\Cz,\widehat R,2^{-k})^2e^{-2^{\alpha k}} \le C^2\sum_{k\ge K}2^{6k}e^{-2^{\alpha k}}\longrightarrow0.\]
Since $\eta$ is arbitrary, for every $\varepsilon>0$,
\[ \lim_{K\to\infty}\limsup_{r\to\infty} \PR\left(\sum_{k\ge K}N(\Cz,\widehat R,2^{-k})^2e^{-2^{\alpha k}}          >\varepsilon\,\middle|\,E_r\right)=0.\]
This is the required entropy condition, so the cited compact criterion gives convergence in $M_{L,c}$.
\end{proof}

Given local time convergence, the convergence of cover times is a simple application of \cite{ACMM}.

\begin{corollary}[Cover times]\label{cor:cover}
For a process $Z$ with state space $F$, let
\[ \tau_{\mathrm{cov}}(Z):=\inf\{t\ge0:\{Z_u:0\le u\le t\}=F\}.\]
Under each of $V_\lambda$ and $W_\delta$, $a_r^{-1}\tau_{\mathrm{cov}}(X^r)\wto\tau_{\mathrm{cov}}(X)$ under the corresponding annealed laws.
\end{corollary}
\begin{proof}
Andriopoulos, Croydon, Margarint and M\'enard \cite[Thm.~1.1]{ACMM} prove for the unit-mass Brownian tree that
\begin{equation}\label{eq:coverpositive}
 \tau_{\mathrm{cov}}(X) =\inf\{t\ge0:L_t(\xi)>0\text{ for every }\xi\in\Tlim\} \quad\text{almost surely}.
\end{equation}
This identity is unchanged by rescaling: multiplying resistance by $a>0$ and measure by $b>0$ multiplies time by $ab$ and local times by $a$. Disintegrating the canonical measure by total mass gives rescaled unit-mass Brownian trees. Thus \eqref{eq:coverpositive} holds almost everywhere for that measure, and remains valid after restriction to either volume-conditioning event.

Represent the convergence of Theorem~\ref{thm:fine} almost surely. The cover-time convergence theorem \cite[Thm.~6.3]{ACMM} has three additional requirements, all satisfied here: the approximating spaces are finite, the limiting process is continuous, and its local times satisfy \eqref{eq:coverpositive}. It gives convergence of the conditional cover-time laws for almost every represented environment sequence. Averaging bounded continuous test functions and using bounded convergence proves the annealed assertion.\qedhere
\end{proof}

Similarly, we also obtain convergence of cover-and-return times.

\begin{corollary}[Cover-and-return times]\label{rem:coverreturn}
For a process $Z$ started at $Z_0$, let $\tau_{\mathrm{cov}}^+(Z)=\inf\{t\ge\tau_{\mathrm{cov}}(Z):Z_t=Z_0\}$. Under either volume conditioning,
\[ a_r^{-1}\tau_{\mathrm{cov}}^+(X^r)\wto\tau_{\mathrm{cov}}^+(X).\]
\end{corollary}
\begin{proof}
Apply \cite[Lem.~8.1]{ACMM}, in the setting of their Theorem~6.3, whose hypotheses were verified in the proof of Corollary~\ref{cor:cover}. Averaging the conditional convergence over the represented environments, as in that proof, gives the annealed assertion.
\end{proof}

To complete the discussion of local times and cover times, we consider how the above results can be transferred to the discrete-time random walk.

\begin{corollary}[Discrete local times]\label{rem:disclt}
Recall that $S$ is discrete-time simple random walk, $\deg(x)=\deg_{\Cz}(x)$ and $\Wb=\ES_{\iic}\deg(0)$. Under either volume conditioning, define the continuous interpolation of discrete occupation counts by
\[ L^{\mathrm{disc},r}_t(x) :=\frac{1}{\Cre r^2\deg(x)}   \int_0^{\Wb a_rt}\mathbf1_{\{S_{\lfloor u\rfloor}=x\}}\,du.\]
Then $S_{\lfloor\Wb a_rt\rfloor}$ and $L^{\mathrm{disc},r}$ converge jointly to $(X,L)$ in the intrinsic path and local-time topology of Theorem~\ref{thm:fine}, and the spatial paths $r^{-1}S_{\lfloor\Wb a_rt\rfloor}$ converge jointly to $\Phi(X)$. (Here the joint assertion uses the same common embeddings for the intrinsic paths and local times, with the additional spatial-path coordinate in $D([0,\infty),\R^d)$ equipped with $J_1$. The limiting conditional law is that of $(X,L,\Phi(X))$ given the spatial
measured tree.) Replacing $t$ by $\theta t$, where $\theta=v_r^{3/2}/(\overline{\mathbf W}a_r)$ as in \eqref{eq:clock}, gives the clock of Theorem~\ref{thm:discrete} and the limits $(X_{\theta t},L_{\theta t},\Phi(X_{\theta t}))$.
\end{corollary}
\begin{proof}

\emph{Intrinsic paths and local times.}

We apply Noda's discrete-time theorem \cite[Thm.~1.9]{NodaDT}, with the intrinsic environment being given by $(\Cz,\widehat R,\mu_{\deg}/(\overline{\mathbf W}v_r),0)$. The resistance and measure scales are $\Cre r^2$ and $\Wb v_r$; both diverge and their product is the time scale $\Wb a_r$. The networks are finite and the limiting compact resistance tree has a finite full-support measure. His Assumption~1.8 consists of:
\begin{enumerate}[(i)]
\item \emph{Convergence of environments.}
The speed measure is $\mu_{\deg}/(\Wb v_r)$, which has full support. Equation~\eqref{lem:degGHP} gives rooted GHP convergence of these measured resistance spaces. For all but countably many radii $b>0$, the closures of their open root-centered $b$-balls, equipped with the induced resistance metrics, restricted speed measures and roots, converge in rooted GHP to the corresponding measured ball in the tree \cite[Lems.~2.14--2.15]{Noda}. This is the required local measured convergence.
\item \emph{Non-explosion and metric entropy.}
Compact GHP convergence makes the resistance diameters tight. A ball larger than the diameter has empty complement, giving the non-explosion condition. The metric is unchanged, so the entropy estimate in Theorem~\ref{thm:fine} still holds. It also holds on every restriction $A\subseteq\Cz$, since $N(A,\widehat R,u)\le N(\Cz,\widehat R,u/2)$: recenter each covering ball that meets $A$ at a point of $A$, doubling its radius.
\end{enumerate}
Noda's theorem gives joint intrinsic path and local-time convergence in the local topology. To obtain the compact formulation, take any joint subsequential representation with the compact GHP environments. The two limits have the same underlying rooted measured space, by continuity of the forgetful maps. On this representation the diameters are bounded, so the rooted boundedly compact embedding of \cite[Thm.~2.19]{NodaDT} places all spaces in one compact ball. Local convergence of spaces, measures and local times is therefore global in that ball, which is the compact convergence characterized in \cite[Lem.~6.1]{ACMM}. His local times are occupation counts divided by the vertex degree, then by the resistance scale \cite[Eq.~(1.6)]{NodaDT}. Their continuous time interpolation is exactly $L^{\mathrm{disc},r}$ in the statement.

\emph{Including the spatial paths.}
Take a joint subsequential representation of the spatial environments in \eqref{lem:degGHP} and the intrinsic environments with their conditional path/local-time laws just obtained. The two limiting copies $\Tlim$ and $\Tlim'$ have the same underlying rooted measured space, by continuity of the forgetful maps.

For $f_r(x)=x/r$, spatial-environment convergence bounds the ranges, and \cite[Lem.~7.3(b)]{Croydon-rf} gives uniform equicontinuity in the resistance metrics. Arzel\`a--Ascoli in the compact embedding for local times therefore gives, along a further subsequence, a continuous map $\psi:\Tlim'\to\R^d$ with  $f_r(x_r)\to\psi(\xi)$ whenever $x_r\to\xi$. Uniqueness of the spatial GHP limit gives a rooted measure-preserving isometry $h:\Tlim'\to\Tlim$ satisfying $\psi=\Phi\circ h$.

The limiting conditional path/local-time law on $\Tlim'$ is the canonical Brownian law identified by Noda's theorem. Transport by $h$ gives the law of $(X,L)$ on $\Tlim$. Under the coupling of \cite[Lem.~6.1]{ACMM}, convergence of the intrinsic paths and spatial maps, and continuity of the limiting path, therefore give convergence of the spatial paths to $\Phi(X)$ jointly with the local times. This identifies every subsequential limit of the environments and conditional laws. Averaging proves the asserted joint annealed convergence.
\end{proof}

\emph{Discrete cover times.}
Let $Z$ be the constant-speed continuous-time walk with jump chain $S$ and independent mean-one exponential holding times. The degree-measure convergence and entropy estimates used above also give the joint process and local-time convergence for $Z$, with clock $\Wb a_r$, by \cite[Thm.~1.10]{Noda}. Applying \cite[Thm.~6.3 and Lem.~8.1]{ACMM} as in Corollaries~\ref{cor:cover} and~\ref{rem:coverreturn} therefore gives the cover and cover-and-return limits for $Z$. If $T_n$ is its $n$th jump time, then
\[ \tau_{\mathrm{cov}}(Z)=T_{\tau_{\mathrm{cov}}(S)},\qquad \tau_{\mathrm{cov}}^+(Z)=T_{\tau_{\mathrm{cov}}^+(S)}.\]
The holding-time law of large numbers gives $T_{\lfloor\Wb a_rt\rfloor}/(\Wb a_r)\to t$ uniformly on compact time intervals, and likewise  for the inverse clock. Together with tightness of the rescaled cover times, this proves the discrete-time assertions of Remark~\ref{rem:discrete-fine}.

\subsection{Heat kernels and mixing times}\label{ssec:heatkernels}

We next turn to the convergence of heat kernels and mixing times, as stated in Theorem \ref{thm:fine-intro}(iii),(iv). Heat-kernel convergence requires only compact resistance-space convergence. In particular, we combine the heat-kernel equicontinuity estimate of~\cite{Noda-collisions} with the semigroup convergence of~\cite{Croydon-rf}. The speed measures may be arbitrary full-support finite measures; for graph walks these include rescaled degree measures. Let $(F,R)$ be a nonempty compact resistance space with regular resistance form $\mathcal E$, and let $m$ be a full-support finite Borel measure with $0<m(F)<\infty$. Write $p_t(x,y)$ for the jointly continuous transition density, relative to $m$, of its conservative process. The spectral facts needed below hold for these spaces by the proof of \cite[Cor.~4.3]{CHK12}.

To compare heat kernels on different spaces, we use \emph{correspondences}: a subset $\mathcal R\subseteq F_1\times F_2$ is a correspondence if both coordinate projections are surjective. Thus every point of each space occurs in at least one pair in $\mathcal R$. The following result summarises various conclusions from the literature. (See \cite{CH-llt} for an introduction to the general notion of a local limit theorem, and more detailed arguments showing how convergence of processes and equicontinuity of heat kernels give convergence of the latter.)

\begin{proposition}[Deterministic uniform convergence of transition densities]\label{prop:hkconv}
For $j\ge1$ let $(F_j,R_j,m_j)$ and $(F,R,m)$ satisfy the compact resistance-space and full-support finite-measure assumptions stated at the start of Section~\ref{ssec:heatkernels}, all isometrically embedded in a common compact metric space $(\mathcal M,d)$, with correspondences $\mathcal R_j\subseteq F_j\times F$ satisfying $\varepsilon_j:=\sup_{(x,\xi)\in\mathcal R_j}d(x,\xi)\to0$, and with $m_j\to m$ weakly on $\mathcal M$. Then for all $0<t_0<t_1<\infty$,
\[\sup_{t\in[t_0,t_1]}\ \sup\Big\{\abs{p^{j}_t(x,y)-p_t(\xi,\zeta)}:\ (x,\xi),(y,\zeta)\in\mathcal R_j\Big\}\ \longrightarrow\ 0 .\]
\end{proposition}

\begin{proof}
Choose roots paired by $\mathcal R_j$. Compact GHP convergence gives the local measured convergence by \cite[Lems.~2.14--2.15]{Noda}. The boundedness and equicontinuity estimate \cite[Lem.~8.26]{Noda-collisions} applies to these full-support speed measures. Since a fixed rooted ball contains all the spaces, it gives uniform boundedness and equicontinuity in time and both spatial variables on $[t_0,t_1]$.

Compactness and the preceding equicontinuity bounds give, along a further subsequence of any subsequence, a continuous kernel limit $q$ on $[t_0,t_1]\times F^2$, with convergence along the correspondences. The semigroup convergence \cite[Prop.~5.1]{Croydon-rf} applies from every sequence of starting points $x_j\to x$ in $\mathcal M$; its non-explosion condition holds because the resistance diameters are uniformly bounded. For $t\in[t_0,t_1]$ and $f\in C(\mathcal M)$,
\[
\begin{aligned}
 \int_F q_t(x,y)f(y)\,m(dy)
 &=\lim_{j\to\infty}\int_{F_j}p_t^j(x_j,y)f(y)\,m_j(dy)\\
 &=\int_F p_t(x,y)f(y)\,m(dy).
\end{aligned}
\]
The first equality uses the kernel convergence and $m_j\weak m$; the second is the semigroup convergence. Thus $q_t(x,\cdot)=p_t(x,\cdot)$ $m$-almost everywhere. Continuity and full support of $m$ give equality everywhere. Every subsequential kernel limit is therefore $p$, proving the asserted uniform convergence.
\end{proof}

In our setting, the above result implies the following.

\begin{corollary}[Local limit theorem]\label{cor:llt}
Fix one of $V_\lambda$ or $W_\delta$, with its corresponding limiting law. Fix a deterministic sequence of scales tending to infinity and a
Skorokhod representation on which the resistance-space convergence in \eqref{eq:resGHP} holds almost surely. Place all the resistance spaces and the tree isometrically in one compact metric space, with Hausdorff convergence of the spaces and weak convergence of their measures, as in Section~\ref{lem:croydonhyp} and \cite[Lems.~2.7, 7.3]{Croydon-rf}. Choose $\varepsilon_r\downarrow0$ larger than its Hausdorff and root errors and set $\mathcal R_r=\{(x,\xi):d_{\mathcal M}(x,\xi)\le\varepsilon_r\}$, where $d_{\mathcal M}$ is its ambient metric. Let $p^r$ be the transition density of $(X^r_{a_rt})$ relative to $\widehat\mu_r=\mu/(\Cvo r^4)$, and $p$ that of $X$ relative to $\mu_\Tlim$. Almost surely, for every $0<t_0<t_1<\infty$,
\[ \sup_{t\in[t_0,t_1]}\sup_{(x,\xi),(y,\zeta)\in\mathcal R_r} \abs{p^r_t(x,y)-p_t(\xi,\zeta)}\longrightarrow0.\]
The same holds for the densities relative to the invariant probability measures $\pi_r=\widehat\mu_r/\widehat\mu_r(\Cz)$ and  $\pi=\mu_\Tlim/\mu_\Tlim(\Tlim)$.
\end{corollary}

\begin{proof}
On the probability-one event of resistance-space convergence,
Proposition~\ref{prop:hkconv} applies to every compact interval
$[t_0,t_1]\subset(0,\infty)$. Densities relative to the invariant
probability measures are $k^r=\widehat\mu_r(\Cz)p^r$ and
$k=\mu_\Tlim(\Tlim)p$, so their convergence follows from total-mass convergence.
\end{proof}

Moreover, we readily obtain from this, the convergence of mixing times. (See \cite{CHK12} for a general discrete-time result in this direction.)

\begin{corollary}[Mixing times]
For a compact resistance space $(F,R,m)$, put $\pi=m/m(F)$ and $k_t(x,y)=m(F)p_t(x,y)$, where $p_t$ is the transition density relative to $m$. For $q\in[1,\infty]$ and $\varepsilon\in(0,1)$ define
\[ t^q_{\mathrm{mix}}(\varepsilon) :=\inf\left\{t>0:\sup_{x\in F}\norm{k_t(x,\cdot)-1}_{L^q(\pi)}\le\varepsilon\right\}.\]

Let $t^q_{\mathrm{mix}}(X^r;\varepsilon)$ denote this mixing time for the unrescaled variable-speed walk $X^r$. Under each of $V_\lambda$ and $W_\delta$, with the corresponding limiting environment law,
\[  a_r^{-1}t^q_{\mathrm{mix}}(X^r;\varepsilon)  \ \wto\ t^q_{\mathrm{mix}}(X;\varepsilon).\]
The limiting random variable is almost surely finite and strictly positive.
\end{corollary}

\begin{proof}
We use the argument of \cite[Thm.~1.4, Prop.~3.2]{CHK12}. Their approximating kernels are smoothed discrete-time kernels and their threshold is $1/4$; the following details give the continuous-time version for our threshold $\varepsilon\in(0,1)$. On the representation of Corollary~\ref{cor:llt}, the invariant probability measures converge and $k^r$ converges uniformly along the correspondences. Write
\[ d_q(\xi,t)=\|k_t(\xi,\cdot)-1\|_{L^q(\pi)},\qquad D_q(t)=\sup_{\xi\in\Tlim}d_q(\xi,t),\]
and define $D_q^r$ similarly. For $q<\infty$, select partners $s_r(y)$ and put $\bar\pi_r=(s_r)_*\pi_r\weak\pi$. Uniform kernel convergence permits replacing $k_t^r(x,y)$ by $k_t(\xi,s_r(y))$ in the $q$th-power row integrals, uniformly in $t$ on a compact interval and in $(x,\xi)\in\mathcal R_r$. The remaining integrals converge uniformly because $\{|k_t(\xi,\cdot)-1|^q:(\xi,t)\in\Tlim\times[t_0,t_1]\}$
is compact in $C(\Tlim)$; use a finite uniform-norm net and $\bar\pi_r\weak\pi$. Taking roots and then suprema gives $D_q^r\to D_q$ locally uniformly on $(0,\infty)$. For $q=\infty$, full support and continuity identify the row norms with suprema, and the same conclusion follows directly from the surjectivity of the correspondences.

The limiting compact resistance space has nonatomic full-support probability measure $\pi$, by Theorem~\ref{thm:limitproperties}(i). Thus \cite[Cor.~4.3, Lem.~3.1]{CHK12} applies: each $d_q(\xi,\cdot)$ is strictly decreasing, tends to zero, and has liminf at least $2$ at zero. Joint continuity makes $D_q$ continuous. For $s<t$, a maximizer $\xi_t$ gives $D_q(t)=d_q(\xi_t,t)<d_q(\xi_t,s)\le D_q(s)$; Dini's theorem gives $D_q(t)\to0$ at infinity. Hence $D_q$ crosses $\varepsilon$ at a unique finite positive time $t_*$. For $0<t_-<t_*<t_+$, profile convergence gives $D_q^r(t_-)>\varepsilon>D_q^r(t_+)$ eventually. Semigroup contraction makes $D_q^r$ nonincreasing, so
\[ t_-\le a_r^{-1}t^q_{\mathrm{mix}}(X^r;\varepsilon)\le t_+.\]
Let $t_-,t_+\to t_*$. This proves almost-sure convergence on the representation and therefore convergence in distribution under the original conditioned law.
\end{proof}

\subsection{Collisions of independent walks}\label{ssec:collisions}

Collisions of two random walks are space-time points where the two processes coincide. In \cite{Noda-collisions}, a detailed study of space-time collision measures was presented. Such measures record the full information of collisions. Whilst such a conclusion can be deduced in our setting, to simplify presentation, we concentration here on the collision local time, which drops the spatial information. For the variable-speed random walk, the main \cite[Assumption 9.19]{Noda-collisions} requires no further input than the lower mass bound of Section \ref{ssec:msLMB}. From this, we readily obtain Theorem \ref{thm:fine-intro}(v) by applying \cite[Theorem 9.20]{Noda-collisions}. To obtain the corresponding result for the constant-speed random walk and discrete-time random walk, we need to additionally verify the convergence of squared degree measures. In particular, for $p\ge1$, we define:
\[ \mu_{\deg^p}:=\sum_{x\in\Cz}\deg_{\Cz}(x)^p\delta_x,\qquad \kappa_j:=\ES_{\iic}[\deg_{\Cz}(0)^j]\quad(j=1,2).\]
Thus $\mu_{\deg^1}=\mu_{\deg}$, and, by \eqref{eq:holdingmean}, the associated process is the constant-speed walk run at speed $\kappa_1a_r$. For \cite[Assumption 9.19]{Noda-collisions}, we require that, simultaneously with the convergence of $\mu_{\deg^1}=\mu_{\deg}$, we have the convergence of $\mu_{\deg^2}$, but this is a ready consequence of the pattern theorem.

\begin{lemma}[Noda's assumptions for collisions]\label{rem:noda-collisions}
Under each of $V_\lambda$ and $W_\delta$, with its parameter positive and fixed, our clusters with unit edge conductances satisfy \cite[Assumption 9.19]{Noda-collisions}. The resistance and measure scales are respectively $\Cre r^2$ and $\kappa_1v_r$, with $\kappa_1=\Wb$ from Section~\ref{sec:discrete}.
\end{lemma}

\begin{proof}
The degree and squared degree are bounded nonnegative local functionals, with strictly positive IIC means. Applying  Theorem~\ref{thm:pattern}(ii) to both weights, as in \eqref{lem:degGHP}, gives jointly
\[ \left(\Cz,\widehat R,0,       \frac{\mu_{\deg}}{\kappa_1v_r},       \frac{\mu_{\deg^2}}{\kappa_1v_r}\right) \wto
 \left(\Tlim,d_\Tlim,o,\mu_\Tlim,       \frac{\kappa_2}{\kappa_1}\mu_\Tlim\right).\]
The convergence is in the compact rooted GHP topology with both measures. For all but countably many radii, the rooted resistance balls,
with their induced metrics and both restricted measures, converge in rooted GHP by \cite[Lems.~2.14--2.15]{Noda}, applied to each measure.
Here each ball is the closure of the open ball, and we exclude the union of the two exceptional sets of radii. This gives the local convergence required in \cite[Assumption 9.19]{Noda-collisions}(i). The rescaled resistance diameters are tight, so, as its radius tends to infinity, a rooted ball contains the whole cluster with probability tending to one, uniformly for large $r$. The resistance to its empty complement is infinite, proving \cite[Assumption 9.19]{Noda-collisions}(ii).

For \cite[Assumption 9.19]{Noda-collisions}(iii), let $D_L$ be the degree of the range-$L$ lattice. For all sufficiently large $r$, the conditioned clusters have at least two vertices, so $1\le\deg_{\Cz}(x)\le D_L$ throughout $\Cz$. Given $\eta>0$, Lemma~\ref{thm:msLMB} therefore gives a deterministic $c_\eta>0$ such that, for all sufficiently large $r$, with conditional probability at least $1-\eta$,
\[ \inf_{x\in\Cz} \frac{\mu_{\deg}(B_{\widehat R}(x,u))}{\kappa_1v_r} \ge c_\eta u^3\qquad(0<u<1).\]
Indeed, $u^2/\log(1/u)\ge u^3$ for $u\le e^{-1}$; above the cutoff $u_0$ of that lemma, use the bound at $u_0$ and decrease the constant.
This weaker polynomial bound suffices with $\alpha=3$ and $q=4$ in Noda's condition. The required higher-degree mass is tight since
\[ \frac{\mu_{\deg^5}(\Cz)}{\kappa_1v_r}  \le \frac{D_L^5}{\kappa_1}\,\widehat\mu_r(\Cz),\]
and the right-hand side is tight by Lemma~\ref{thm:msLMB}. These global bounds imply the required bounds on every rooted ball.
\end{proof}

As a consequence of this result, we obtain the following adaptation of Theorem \ref{thm:fine-intro}(v) for the constant-speed random walk.

\begin{corollary}[Collision local time]\label{cor:collisions}
Fix one of $V_\lambda$ or $W_\delta$, with its parameter positive and fixed. Conditional on $\Cz$, let $Z^{r,1}$ and $Z^{r,2}$ be independent continuous-time simple random walks started at $0$, each with mean-one exponential holding times. Conditional on the limiting measured tree, let $X^1,X^2$ be independent copies of $X$, started at $o$. Write $C$ for the collision local time, as defined in the statement of Theorem \ref{thm:fine-intro}. With $\kappa_1,\kappa_2$ as in Lemma~\ref{rem:noda-collisions},
\[ \left(\frac1{\Cre r^2}       \int_0^{\kappa_1a_rt}       \mathbf1_{\{Z^{r,1}_s=Z^{r,2}_s\}}\,ds\right)_{t\ge0} \ \wto\ \left(\frac{\kappa_2}{\kappa_1}C_t\right)_{t\ge0}\]
under the annealed law, in $C([0,\infty),\R)$ with uniform convergence on compact time intervals. This convergence is joint with the rescaled measured resistance space and the walks $(Z^{r,i}_{\kappa_1a_rt})_{t\ge0}$, $i=1,2$, with respect to common isometric embeddings as in Corollary~\ref{thm:tree}.
\end{corollary}

\begin{proof}
Apply \cite[Thm.~9.20]{Noda-collisions} using Assumption~9.19, verified in Lemma~\ref{rem:noda-collisions}. By \cite[Eq.~(9.60)]{Noda-collisions}, the total mass of the rescaled collision measure up to time $t$ is
\[ \kappa_1v_r\int_0^t   \mathbf1_{\{Z^{r,1}_{\kappa_1a_rs}                 =Z^{r,2}_{\kappa_1a_rs}\}}\,ds =\frac1{\Cre r^2}\int_0^{\kappa_1a_rt}   \mathbf1_{\{Z^{r,1}_s=Z^{r,2}_s\}}\,ds.\]
Its limiting weighting measure is $(\kappa_2/\kappa_1)\mu_\Tlim$, so linearity of the Revuz correspondence identifies the limiting total mass as $(\kappa_2/\kappa_1)C_t$. Compactness permits taking total spatial masses; the resulting increasing functions converge uniformly on compact time intervals because the limit is continuous.
\end{proof}

\begin{remark}[Discrete-time collisions]
Since the product process $(Z^1,Z^2)$ of Corollary \ref{cor:collisions} has mean $1/2$ exponential holding times, a corresponding statement readily follows for the discrete-time random walks. (Cf.\ the law of large numbers used in the time change used to prove Theorem \ref{thm:discrete}.)
\end{remark}

\begin{remark}[Chemical-height conditioning]\label{rem:heightextension}
All conclusions above stated under $V_\lambda$ or $W_\delta$ also hold under $H_s$, for every fixed $s>0$, with limiting environment law $\NM(\cdot\mid\mathrm{rad}(\Tlim,o)>s)$ and the same constants. This includes the measure and walk limits, the lower-mass bounds, local times, cover times, heat kernels, mixing times and collision local times, with their stated joint and conditional interpretations. The proofs above use volume conditioning; Appendix~\ref{app:height} gives this separate extension. The ISE limit as $\delta\downarrow0$ remains the iterated limit in Corollary~\ref{cor:ise}.
\end{remark}

\appendix
\section{Chemical-height conditioning}\label{app:height}

In this appendix, we add details towards the verification of Remark \ref{rem:heightextension}. We write $R=\mathrm{rad}(\Tlim,o)$ for the radius of the limiting tree. In our argument, we will apply the small-volume estimate of~\cite[Lem.~6.9]{BRH} and the cutoff argument that appears in the proof of~\cite[Cor.~1.8]{BRH}. Put
\[ R_r:=\max_{x\in\Cz}\frac{\dre(0,x)}{\Cre r^2}.\]
The metric comparison in \cite[Lem.~6.7]{BRH} implies
\begin{equation}\label{eq:heightcomparison}
 \left|\frac{H}{\Cch r^2}-R_r\right|\longrightarrow0
 \qquad\text{in probability under }V_\lambda.
\end{equation}
Indeed, for this normalization, apply that lemma at scale $r'=(\lambda\Cvo)^{1/4}r$, so that $\{|\Cz|\ge(r')^4\}=V_\lambda$, divide by the fixed metric constants and $r^2$, and take the maxima of the distances from the root.

\begin{lemma}[Conditioning transfer]\label{lem:transfer}
The convergence of $\mathbf K_r$ in Theorem~\ref{thm:BRH}(ii) holds under $H_s$, with limiting law $\NM(\cdot\mid R>s)$. More generally, let $Z_r$ be a random element of a separable metric space carrying the rooted measured resistance space of $\mathbf K_r$ as a continuous coordinate. Let $\widetilde{\NM}$ be a measure whose marginal on that coordinate is the corresponding projection of $\NM$. If, for every $\lambda>0$, the law of $Z_r$ under $V_\lambda$ converges to $\widetilde{\NM}(\cdot\mid \mu_\Tlim(\Tlim)\ge\lambda)$, then its law under $H_s$ converges to $\widetilde{\NM}(\cdot\mid R>s)$. Moreover,
\begin{equation}\label{eq:smallvolume}
 \lim_{\lambda\downarrow0}\limsup_{r\to\infty} r^2\PR(H_s\setminus V_\lambda)=0.
\end{equation}
\end{lemma}

\begin{proof}
Set $c_*=[C_{\mathrm{prob}}\NM(\mu_\Tlim(\Tlim)\ge1)]^{-1}$.

The intrinsic estimate of \cite[Lem.~6.9]{BRH}, which requires only \textup{(A)}, states that for every $\varepsilon>0$ there is $\delta>0$
such that, for every integer $n\ge1$,
\[ \PR(H\ge n,\ |\Cz|\le\delta n^2)\le\varepsilon n^{-1}.\]
Set $n_r=\lfloor s\Cch r^2\rfloor$. For all sufficiently large $r$, $n_r\ge s\Cch r^2/2$. Thus, whenever $0<\lambda\le\delta s^2\Cch^2/(4\Cvo)$,
\[ r^2\PR(H_s\setminus V_\lambda) \le r^2\PR(H\ge n_r,\ |\Cz|\le\delta n_r^2) \le\frac{2\varepsilon}{s\Cch}.\]
Since $\varepsilon$ is arbitrary, this proves \eqref{eq:smallvolume}.

For the joint assertion take a bounded continuous test function $F$ of $Z_r$, and write $F_r$, $F_\infty$ for its evaluations on the discrete and limiting objects. The spatial-environment assertion is the case $Z_r=\mathbf K_r$ and $\widetilde{\NM}=\NM$.  Theorem~\ref{thm:BRH}(i), the mass scaling in Theorem~\ref{thm:limitproperties}(ii), and the Portmanteau theorem give, at fixed $\lambda>0$,
\begin{align*}
 r^2\ES[F_r;H_s\cap V_\lambda]
 &=r^2\PR(V_\lambda)\,
   \ES[F_r\mathbf1_{\{H/(\Cch r^2)>s\}}\mid V_\lambda]\\
 &\longrightarrow c_*\widetilde{\NM}[F_\infty;R>s,\mu_\Tlim(\Tlim)\ge\lambda].
\end{align*}
Indeed, under $V_\lambda$, the resistance radius $R_r$ converges jointly with the tested object to $R$, by radius continuity. Equation~\eqref{eq:heightcomparison} gives the same joint limit with $H/(\Cch r^2)$ in place of $R_r$. The absence of an atom at $s$, from Theorem~\ref{thm:limitproperties}(ii), justifies the threshold indicator. The omitted part is bounded in absolute value by $\|F\|_\infty r^2\PR(H_s\setminus V_\lambda)$. Let $r\to\infty$ and then $\lambda\downarrow0$; \eqref{eq:smallvolume} and bounded convergence on $\{R>s\}$ give $r^2\ES[F_r;H_s]\to c_*\widetilde{\NM}[F_\infty;R>s]$. Taking $F\equiv1$ and dividing proves the assertion.
\end{proof}

For other percolation events $B_r$, the same cutoff gives
\begin{equation}\label{eq:heightdeviation}
 \PR(B_r\mid H_s)\le  \frac{r^2\PR(V_\lambda)\PR(B_r\mid V_\lambda)        +r^2\PR(H_s\setminus V_\lambda)}{r^2\PR(H_s)}.
\end{equation}
The denominator has a positive limit by Lemma~\ref{lem:transfer}. Consequently, if $\PR(B_r\mid V_\lambda)\to0$ for every $\lambda>0$, then $\PR(B_r\mid H_s)\to0$: first let $r\to\infty$, then $\lambda\downarrow0$. The same inequality transfers tightness bounds: choose $\lambda$ so that the omitted-small-volume term is small, then choose the tightness threshold under that fixed $V_\lambda$.

\begin{proof}[Proof of Remark~\ref{rem:heightextension}]
Lemma~\ref{lem:transfer} gives resistance spatial-environment convergence under $H_s$. The deterministic process-convergence argument of Section~\ref{sec:ctwalk} therefore applies on every almost-sure convergent representation of these environments, retaining the conditional path-law assertion in the metric-space walk limit. The deterministic kernel convergence of Proposition~\ref{prop:hkconv} likewise retains its prescribed-embedding interpretation.

The weighted-measure errors transfer by \eqref{eq:heightdeviation}. For Lemma~\ref{thm:msLMB}, the same bound transfers the lower-mass and volume tightness estimates, with their constants chosen after the volume cutoff. Together with the transferred counting- and degree-measure limits, these entropy bounds verify the same hypotheses of Noda's continuous- and discrete-time theorems. Applying them as in Theorem~\ref{thm:fine} and Corollary~\ref{rem:disclt} retains the random environments together with their conditional path/local-time laws, including the joint spatial identification. The same cover-time implications then give Corollaries~\ref{cor:cover} and~\ref{rem:coverreturn}. For collisions, transfer the degree and squared-degree measures and apply the random-network theorem as in Corollary~\ref{cor:collisions}. Its conditional joint walk/collision law and factor $\kappa_2/\kappa_1$ are unchanged. All these limit laws are restrictions of the same canonical tree and process laws, so the limiting constants and time normalizations remain those stated in the main text.
\end{proof}

\section*{Acknowledgements}

This research was supported by JSPS Grant-in-Aid for Scientific Research (C) 24K06758, and the Research Institute for Mathematical Sciences, an International Joint Usage/Research Center located in Kyoto University. A. Fribergh is supported by the Natural Sciences and Engineering Research Council of Canada (NSERC) through a Discovery Grant.

\section*{AI statement}

The strategy of proof and the mathematical ideas of this article are due to the authors. Large language models (Fable~5.1, Astra~6.1 and less capable models) were used extensively in the writing of the text. The proof of the bulk pattern theorem, Theorem~\ref{thm:pattern}, given in Section~\ref{sec:pattern}, was substantially simplified by these models compared with the authors' earlier versions. The proofs in Sections~\ref{sec:ctwalk} and~\ref{sec:fine} and in Appendix~\ref{app:height} were first written by these models, following the authors' ideas, and were then simplified by the authors. The authors have carefully checked the whole article and take full responsibility for its content.

\end{document}